\documentclass[12pt,draftcls, onecolumn]{IEEEtran}
\usepackage[utf8]{inputenc}
\usepackage{amsmath,amsfonts,amssymb}
\usepackage{multicol}
\usepackage{comment}
\usepackage{booktabs}
\usepackage{tabularx}
\usepackage{float}
\usepackage{tikz}
\usepackage{amsthm}
\tikzset{>=stealth}
\usepackage{braket}
\usepackage{pgfplots}
\pgfplotsset{compat=1.18}
\usepgfplotslibrary{fillbetween}
\usetikzlibrary{spy}
\usepackage{physics}
\usepackage{cases}
\usepackage{bbm}
\usetikzlibrary{patterns}
\tikzstyle{vertex}=[auto=left,circle,fill=black!25,minimum size=20pt,inner sep=0pt]
\usetikzlibrary{decorations.pathreplacing,calligraphy}
\usepackage[linesnumbered,ruled,vlined]{algorithm2e}
\usepackage[short]{optidef}
\SetKwRepeat{Do}{do}{while}
\renewcommand{\vec}[1]{\ensuremath{\boldsymbol{#1}}}
\usepackage[thinc]{esdiff}

\newtheorem{remark}{Remark}

\allowdisplaybreaks
\title{Network Utility Maximization under Restless Markovian Bandit Feedback: State-Oblivious Learning with Queue Stability}
\author{Mevan Wijewardena, Michael J. Neely, Bhaskar Krishnamachari
\thanks{The authors are with the Electrical Engineering department at the University of Southern California.}
}
\date{December 2025}
\usepackage{pgfplots}
\newtheorem{theorem}{Theorem}
\newtheorem{lemma}{Lemma}
\newtheorem{corollary}{Corollary}[theorem]
\begin{document}
\maketitle
\begin{abstract}
 This paper studies network utility maximization under restless Markovian bandit feedback. The system consists of a collection of mutually interfering channels, each associated with a queue. In every time slot, a controller admits data into the queues and selects a single channel for service. The service provided by the selected channel is unknown when the scheduling decision is made and is observed only after that decision. Each channel state evolves according to an independent restless Markov chain with unknown transition dynamics and continues to evolve even when the channel is not selected. The objective is to maximize a concave utility function of the long-term admission-rate vector while maintaining queue stability. We develop a UCB-based algorithm that combines Lyapunov drift-plus-penalty optimization with regenerative-cycle sampling. The algorithm learns the stationary mean service rates without estimating the full transition matrices and incorporates these estimates into queue-aware admission and scheduling decisions. Over a horizon of $H$ slots, the algorithm achieves an $\mathcal{O}(\log(H)/\sqrt{H})$ utility gap, relative to the optimal stationary state-oblivious stabilizing policy, and a deterministic queue size bound of $\mathcal{O}(\sqrt{H})$, which implies rate-stability. The algorithm does not require knowledge of the stationary mean service
rates or transition matrices, but uses a known positive lower bound on
the spectral gaps of the Markov chains.
\end{abstract}


\section{Introduction}

Network utility maximization is a fundamental problem in the communications and networking literature. Classical formulations commonly assume an i.i.d. stochastic environment together with full knowledge or full observation of the relevant channel states. Real communication systems, however, often exhibit temporally correlated channel conditions and provide only limited channel-state information. These features create a joint learning and control problem: the controller must learn the service environment while simultaneously making admission and scheduling decisions that maximize network utility and maintain queue stability.

In this work, we study network utility maximization under restless Markovian bandit feedback. We consider a system consisting of $n$ mutually interfering channels, each associated with a queue. In every time slot, the controller chooses an admission vector and schedules a single channel for service. It subsequently observes only the service state of the scheduled channel. The service state of each channel evolves according to an independent restless Markov chain with unknown transition dynamics. In particular, every channel continues to evolve even when it is not selected, while its state remains unobserved. We focus on maximizing network utility while maintaining queue stability.

We develop an algorithm that achieves a vanishing utility gap relative to the optimal stationary state-oblivious stabilizing policy, together with deterministic queue-backlog bounds. This policy class suffices for optimality in the corresponding i.i.d. setting, but need not be globally optimal under Markovian dynamics. Nevertheless, attaining this benchmark with unknown dynamics presents additional learning challenges, as also encountered in restless-bandit regret minimization~\cite{Tekin2012}. Our setting further requires optimizing a nonlinear utility of long-term admission rates while maintaining queue stability. Unlike in the i.i.d. setting, the scheduled channel's expected service conditional on the available history and scheduling decision can differ from its stationary mean, complicating the control of queue-weighted service terms in the Lyapunov analysis. Our simulations further illustrate that directly applying a UCB-based policy designed for i.i.d. service to Markovian environments can lead to substantial utility loss relative to the stationary state-oblivious benchmark.

We combine Lyapunov drift-plus-penalty optimization with regenerative-cycle learning, where each cycle schedules the same queue over consecutive slots until specified stopping conditions are met. Observations collected within these cycles yield statistically tractable estimates of stationary service means, which our UCB-based algorithm combines with queue backlogs to guide scheduling, while admission control follows a drift-plus-penalty rule~\cite{neely2022stochastic}. The analysis combines Lyapunov drift arguments, concentration inequalities for regenerative samples, and delayed scheduling. To control the dependence between queue-based decisions and subsequent service, each cycle's queue assignment and associated queue weights are fixed $d$ slots before the cycle begins. The intervening slots allow the restless Markov chains to mix, yielding a conditional service bias that decays exponentially with $d$. This enables finite-horizon utility guarantees and deterministic queue-backlog bounds. This temporal-separation principle is related to both the delayed action implementation in~\cite{Khaleghi2025} and the delay-shift technique used in the Lyapunov analysis of Markov-modulated queueing systems in~\cite{neely-maximal-bursty-ton}.

\subsection{Contributions}
Our main contributions are summarized as follows:
\begin{itemize}
\item Existing work on network utility maximization under partial feedback has largely focused on i.i.d. service environments, while formulations involving partially observed Markovian channels commonly assume known transition dynamics. However, practical communication channels often exhibit temporal correlation, and their transition dynamics may be unavailable to the controller. Motivated by this gap, we study network utility maximization under bandit feedback when the channel service processes evolve as unknown finite-state restless Markov chains. This model jointly captures temporal correlation, partial channel-state observations, unknown channel dynamics, and queue-stability requirements. We develop a UCB-based algorithm that combines regenerative-cycle sampling, delayed scheduling, and Lyapunov drift-plus-penalty optimization. The algorithm learns stationary mean service rates from regenerative samples without explicitly estimating transition matrices. These estimates guide queue-aware scheduling, while admission control follows a drift-plus-penalty rule.

\item  We establish finite-horizon utility and queueing guarantees for the proposed algorithm. Over a horizon of $H$ slots, its expected arrival- and departure-utility gaps relative to the optimal stationary state-oblivious stabilizing policy are both $O(\log(H)/\sqrt{H})$, while every queue satisfies a deterministic $O(\sqrt{H})$ backlog bound. An i.i.d.\ two-queue Bernoulli special case yields an $\Omega(H^{-1/2})$ worst-case lower bound on the expected departure-utility gap. Thus, the departure-utility guarantee is tight in its dependence on $H$ up to a logarithmic factor. The analysis combines regenerative Markov-chain concentration with a delayed scheduling mechanism that exploits mixing to control the dependence between queue-based decisions and subsequent service realizations. 

\item We evaluate the proposed algorithm against policies ranging from uninformed and naive slotwise baselines to oracle benchmarks that know the stationary service rates. The simulations illustrate utility convergence and show that the proposed algorithm approaches the performance of a regenerative policy with known stationary service rates, while outperforming naive policies that ignore temporal dependence in representative scenarios. A controlled experiment with fixed stationary service distributions further illustrates the limitations of naive policies that ignore temporal dependence as temporal correlation increases. We also demonstrate that policies that know the true Markovian dynamics can exploit them to outperform the optimal stationary state-oblivious benchmark.
\end{itemize}

\subsection{Related Work}
Multi-armed bandit (MAB) learning~\cite{Lai1985,Auer2002FinitetimeAO} provides a simple yet powerful framework for sequential decision-making under partial information. The classical stochastic MAB literature studies arms with unknown mean rewards, typically assuming that the rewards generated by each arm are independent and identically distributed across time~\cite{Bubeck2012,lattimore_szepesvári_2020}. Upper-confidence-bound (UCB) algorithms constitute one of the principal approaches to balancing exploration and exploitation in this setting. Numerous extensions of the classical model have also been studied, including adversarial bandits~\cite{Auer2002}, as well as linear, contextual, and combinatorial bandits~\cite{Bubeck2012}.

Markovian bandits replace the i.i.d. reward assumption with a state-dependent reward process governed by a Markov chain. Two distinct models arise depending on how an arm evolves when it is not selected. In the \emph{rested} model, the state of an arm changes only when that arm is selected. In the \emph{restless} model, every arm continues to evolve regardless of whether it is selected, although the learner generally observes only the state of the selected arm. Tekin and Liu~\cite{Tekin2012} study online learning in both rested and restless Markovian bandits with unknown system parameters.

Rested and restless bandits have an extensive history in stochastic control and resource allocation. The Gittins index provides an optimal index policy for classical rested Markovian bandits~\cite{Gittins1979}. Whittle~\cite{Whittle1988} introduced an index policy for restless bandits through a Lagrangian relaxation, and Weber and Weiss~\cite{Weber1990} established asymptotic optimality results for Whittle-type index policies under suitable conditions. These foundational works primarily concern planning problems in which the Markov transition dynamics are known.

A separate line of work considers learning when the Markov transition dynamics or reward parameters are unknown. Anantharam et al.~\cite{Anantharam1987} study asymptotically efficient allocation in rested Markovian bandits. Tekin and Liu~\cite{Tekin2012} develop UCB-based algorithms for both rested and restless models. Ortner et al.~\cite{Ortner2014} consider regret relative to a policy that knows the transition dynamics but has the same partial state observations as the learner. More recent work develops learning algorithms based on UCB methods~\cite{Wang2020}, Thompson sampling~\cite{jung2019regretboundsthompsonsampling}, and optimistic Whittle indices~\cite{Wang2023}. Gai et al.~\cite{gai2011combinatorialmultiarmedbanditproblem,gai2011onlinelearningcombinatorialnetwork} study online learning with combinatorial Markovian rewards in both rested and restless settings. In particular, \cite{gai2011combinatorialmultiarmedbanditproblem} considers a rested combinatorial matching problem, whereas \cite{gai2011onlinelearningcombinatorialnetwork} studies combinatorial network optimization with restless Markovian rewards. Khaleghi~\cite{Khaleghi2025} studies restless linear bandits. These works differ in their structural assumptions and comparator classes, which range from the best fixed subset of arms to transition-aware, belief-based policies.

Most of the above literature optimizes an additive cumulative scalar reward. In contrast, multiuser communication systems frequently require a balance between efficiency and fairness across users. This consideration motivates maximizing a concave utility function of the time-average service or admission-rate vector rather than the total scalar throughput which gives rise to the network utility maximization problem.

Network utility maximization (NUM) is a widely studied framework for allocating network resources while balancing efficiency and fairness. Classical optimization-based formulations interpret rate allocation as the maximization of an aggregate concave utility function subject to network capacity constraints and develop decentralized congestion-control algorithms for solving the resulting optimization problem~\cite{Kelly1997,Kelly1998,Low1999,Mo2000}. Queue-based and stochastic formulations subsequently incorporated admission control, scheduling, and queue-stability requirements~\cite{Stolyar2005,neely2022stochastic}. Neely~\cite{neely-frank-wolfe-ton} studies convergence and adaptation for opportunistic scheduling over time-varying channels, while Sinha et al.~\cite{Sinha2018} consider NUM with heterogeneous flow types in a multihop network. Fu and Modiano~\cite{fu2020learningnumnetworkutilitymaximization} study network utility maximization with unknown utility functions and queueing delay, and Salem et al.~\cite{Salem2022} consider online resource allocation with long-term $\alpha$-fairness objectives. Liang et al.~\cite{Liang2018_} study network utility maximization in adversarial environments.

Several works permit the network environment to evolve according to a Markov process while assuming that its current state is observed. Stolyar~\cite{Stolyar2005} studies the maximization of a concave utility function of time-average network rates subject to queue stability. Although the underlying network mode evolves as an ergodic Markov chain, its current value and the corresponding feasible control set are observed before each control decision. Similarly, Huang and Neely~\cite{huang2010maxweightachievesexacto1v} establish the exact $O(1/V)$ utility-optimality and $O(V)$ backlog tradeoff for Lyapunov optimization under Markovian network dynamics. Their controller also observes the complete current network state before selecting an action. Consequently, these settings do not require the controller to learn the service processes from partial observations. 

A related technique for controlling temporal dependence appears in \cite{neely-maximal-bursty-ton}, which studies scheduling with Markov-modulated arrivals. Its analysis introduces an intentional $T$-slot time shift in a Lyapunov drift expression to control correlations and establish logarithmic delay bounds. Our delayed scheduling mechanism uses a similar idea to control the dependence between queue-based scheduling decisions and subsequent service realizations under Markovian bandit feedback.

A related and growing literature considers utility maximization under bandit or partial feedback. Bandits with concave rewards and convex resource constraints are studied in~\cite{agrawal2014,do2023contextual,agrawal2019bandits}. Wijewardena and Neely~\cite{Wijewardena2025_adap} consider utility maximization under nonstationary bandit feedback and combinatorial constraints on the action space, while Dai and Huang~\cite{Dai2025} study network utility maximization under bandit feedback in nonstationary multihop networks.

There is also a related literature on learning in queueing and scheduling systems. Queueing-bandit formulations study how queues or jobs should be assigned to servers when the service rates are unknown and only the outcomes of the selected assignments are observed~\cite{Krishnasamy2020,Fu2023,Freund2023,Huang2024,Nguyen,Yang2023,wijewardena2026banditbasedrateadaptationsingleserver}. These works primarily focus on queue-length, delay, throughput, or stability objectives rather than maximizing a concave utility function of an endogenously controlled admission-rate vector. Nguyen and Modiano~\cite{Nguyen} combine MaxWeight scheduling with UCB learning in wireless networks with unknown and nonstationary service statistics and establish throughput and stability guarantees under generalized interference constraints.

These lines of work address different components of our problem, but they do not jointly consider concave network utility maximization, queue stability, unknown restless Markovian service processes, and bandit feedback. Temporally correlated service processes create difficulties that do not arise under i.i.d. observations. In particular, estimation and regret analyses for i.i.d. rewards generally rely on temporal independence. Conversely, classical rested and restless Markovian bandit algorithms do not incorporate endogenous admission decisions, nonlinear network utility, or queue-stability requirements. These features couple learning and scheduling through the queue backlogs and require combining Markovian learning with Lyapunov optimization.

The work of Li and Neely~\cite{Li2011} considers network utility maximization over partially observable Markovian channels and is closely related to our setting. However, it assumes known binary, positively correlated Markov transition dynamics and constructs belief-aware randomized round-robin policies. In contrast, we consider unknown Markovian dynamics over arbitrary finite state spaces and learn the stationary service means without explicitly estimating the transition matrices.

Ornee et al.~\cite{ornee2026onlineschedulingthroughputmaximization} study online scheduling over Markovian channels with unknown statistics and partial ACK/NACK feedback. Their objective is to maximize additive expected throughput, and their model does not incorporate endogenous admission control, concave network utility, or queue-stability requirements. Our work instead maximizes a concave utility function of the time-average admission-rate vector while ensuring the stability of the corresponding queues.

Unlike classical i.i.d. stochastic bandits, for which an optimal policy with known mean rewards repeatedly selects the arm or subset of arms with the largest means, the Markovian-bandit literature considers several comparator classes. Tekin and Liu~\cite{Tekin2012} study weak regret relative to the fixed subset of arms with the largest stationary mean rewards. This benchmark is state-oblivious and does not exploit the temporal correlation of the reward processes. Stronger benchmarks explicitly use the Markov structure. For example, Restless-UCB~\cite{Wang2020} measures regret relative to an optimal transition-aware policy that knows the transition matrices and state-dependent reward functions but, like the learner, observes only the selected arm. Such a policy may condition its decisions on the most recently observed state of each arm and the time elapsed since that observation. Table~\ref{tab:related_work} compares representative related work in terms of the environment, feedback model, required model knowledge, objective, and queue-stability guarantees.

\begin{table}[t]
\centering
\caption{Comparison with representative related work.}
\label{tab:related_work}
\scriptsize
\setlength{\tabcolsep}{2.5pt}
\renewcommand{\arraystretch}{1.15}
\begin{tabularx}{\textwidth}{
    @{}
    >{\raggedright\arraybackslash}p{0.21\textwidth}
    >{\raggedright\arraybackslash}p{0.12\textwidth}
    >{\raggedright\arraybackslash}p{0.14\textwidth}
    >{\raggedright\arraybackslash}X
    >{\raggedright\arraybackslash}p{0.14\textwidth}
    >{\centering\arraybackslash}p{0.08\textwidth}
    @{}
}
\toprule
\textbf{Work} &
\textbf{Environment} &
\textbf{Feedback} &
\textbf{Learning/model knowledge} &
\textbf{Objective} &
\shortstack{\textbf{Queue}\\\textbf{stability}} \\
\midrule

Static NUM~\cite{Kelly1997,Kelly1998,Low1999,Mo2000}
& Static
& --
& Known parameters
& Concave utility
& -- \\
\hline
Queue-based NUM~\cite{neely2022stochastic,Sinha2018}
& I.i.d./time varying
& Full state
& Statistics not required
& Concave utility
& Yes \\
\hline
Markovian NUM~\cite{Stolyar2005,huang2010maxweightachievesexacto1v}
& Markovian
& Full state
& Statistics not required
& Concave utility
& Yes \\
\hline
Partially observed Markovian NUM~\cite{Li2011}
& Markovian
& Bandit
& Known Markov dynamics
& Concave utility
& Yes \\

\hline
Concave-utility bandits~\cite{agrawal2014,agrawal2019bandits,do2023contextual,Wijewardena2025_adap}
&  I.i.d./contextual /nonstationary
& Bandit
& Unknown reward statistics
& Concave reward
& No \\
\hline
Bandit NUM~\cite{Dai2025}
& I.i.d. /nonstationary
& Bandit
& Unknown service/arrival rates
& Concave utility
& Yes \\
\hline
Queueing bandits~\cite{Krishnasamy2020,Fu2023,Freund2023,wijewardena2026banditbasedrateadaptationsingleserver}
& Primarily i.i.d.
& Bandit
& Unknown service rates
& Stability/delay
& Yes \\
\hline
Markovian bandits~\cite{Tekin2012,Wang2020,
gai2011onlinelearningcombinatorialnetwork,ornee2026onlineschedulingthroughputmaximization,Khaleghi2025}
& Markovian
& Bandit
& Unknown Markov dynamics
& Scalar reward
& No \\
\hline
\textbf{This work}
& \textbf{Restless Markovian}
& \textbf{Bandit}
& \textbf{Unknown Markov dynamics}
& \textbf{Concave utility}
& \textbf{Yes} \\

\bottomrule
\end{tabularx}
\end{table}

\section{General System Model}
We consider a discrete-time queueing system consisting of $n$ queues indexed by
$\mathcal{N}=\{1,\ldots,n\}$. During time slot $t$, a controller chooses an admission vector $\vec{A}(t)\in[0,1]^n$, where $A_i(t)$ denotes the amount of data admitted to queue $i$, measured in normalized units of information. In addition, the controller also schedules the queues for service. Let $\vec{Y}(t) \in \{0,1\}^n$, with $\sum_{i=1}^n Y_i(t) = 1$, where $Y_i(t) = 1$ if queue $i$ is scheduled for service in time slot $t$. At each time slot, nature generates a service vector $\vec{S}(t)=\big(S_1(t),\ldots,S_n(t)\big)\in[0,1]^n$,
where we assume $\{S_i(t):t \in \mathbb{N}\}$ is a finite state Markov chain with unknown dynamics. When the controller selects
the scheduling decision $\vec{Y}(t)$, queue $i$ receives $Y_i(t)S_i(t)$ units of service. Consequently, the queue dynamics evolve according to
\begin{align}\label{eqn:queue_eqn_2}
Q_i(t+1)
=
\left[
Q_i(t)
+
A_i(t)
-
Y_i(t)S_i(t)
\right]^+,
\qquad
i\in\mathcal N.
\end{align}

We measure admissions, queue backlogs, and service in normalized units of information. Specifically, one normalized unit corresponds to the information contained in $M$ fixed-size packets, where $M$ is a normalization constant determined by the system bandwidth, slot duration, and packet size. Thus, $Q_i(t)$ represents the outstanding transmission workload, and when queue $i$ is scheduled in slot $t$, the service realization $S_i(t)$ corresponds to $S_i(t)M$ packet-equivalents of service. In the special case in which the service processes are binary, so that $S_i(t)\in\{0,1\}$ for all $i$ and $t$, the model reduces to an on-off service model: a scheduled transmission provides either no service or one full normalized unit.

More generally, fractional service can be interpreted through rateless or incremental-redundancy coding. Under such schemes, the transmitter progressively sends coded symbols, and the receiver accumulates useful information across multiple transmissions until sufficient information has been collected to decode the corresponding message~\cite{erez2012rateless,urgaonkar2012optimal,sun2013network}. Thus, a transmission that does not by itself enable decoding can nevertheless make useful progress toward eventual decoding. Under this interpretation, $A_i(t)$ is the normalized amount of data admitted to queue $i$, whereas $S_i(t)$ is the normalized amount of useful information accumulated by the receiver when channel $i$ is scheduled. The fluid normalization permits fractional admission decisions, while information accumulation provides a physical interpretation for fractional service values.

The controller does not observe the service vector $\vec{S}(t)$. Instead, after
selecting the scheduling action, it observes only the realized service $\vec{Y}(t)\odot\vec{S}(t)$, where $\odot$ denotes the Hadamard (element-wise) product. Thus, the controller
receives bandit feedback on the service process.

The objective is to maximize the long-term network utility

\[
\liminf_{H\rightarrow\infty}
\phi\!\left(
\mathbb{E}\left\{\vec{\bar{A}}(H)\right\}
\right),
\]
where $\vec{\bar{A}}(H) = \frac{1}{H}\sum_{t=1}^H\vec{A}(t)$ subject to all queues being mean-rate stable, i.e.,

\[
\lim_{T\rightarrow\infty}
\frac{\mathbb{E}[Q_i(T)]}{T}
=
0,
\qquad
\forall i\in\mathcal N.\]

\subsection{Notations and Assumptions}
For a positive integer $m$, let $[m]=\{1,\ldots,m\}$.
Below we state the assumptions.
\begin{itemize}
\item[\textbf{A1}] The function $\phi$ is concave and entrywise
nondecreasing. At every $\vec{x}\in[0,1]^n$, it admits a
supergradient whose components have absolute value at most $B$.
We denote such a chosen supergradient by
$\bigl[\partial\phi(\vec{x})/\partial x_1,\ldots,
\partial\phi(\vec{x})/\partial x_n\bigr]$, using the gradient
when $\phi$ is differentiable. Hence, we have $\partial\phi(\vec{x})/\partial x_i \leq B$ for each $i \in \mathcal{N}$ and $\phi$ is
$\sqrt{n}B$-Lipschitz continuous with respect to the Euclidean norm.
 \item[\textbf{A2}] Given $\vec{c} \in \mathbb{R}^n$, we have access to the solution of the problem $\max_{\vec{x} \in [0,1]^n}[\phi(\vec{x}) + \sum_{i=1}^n c_i x_i]$.

\noindent
\textbf{Note: }This is valid for most separable functions $\phi$. For instance, when $\phi$ has a proportionally fair structure $\phi(\vec{x}) = \sum_{i=1}^n \ln(1+ \beta x_i)$, where $\beta \in \mathbb{R}_+$, the problem in \textbf{A2} has an explicit solution.

\item[\textbf{A3}] For each $i \in \mathcal{N}$, $S_i(t)$ evolves as an independent restless, irreducible, and aperiodic Markov chain with a finite-state space $\mathcal{S}_i=  \{s^i_1,\dots,s^i_{m_i}\}$, where $s^i_k \in [0,1]$. Also, the transition probability matrix $\vec{P}^i$  is given by $P^i_{k,l} = \mathbb{P}\{S_i(t+1) = s^i_l|S_i(t) = s^i_k\}$ where we assume that $\vec{P}^i$ is unknown to the controller. For each $k \in [m_i]$, let $\pi^i_k$ denote the stationary probability for state $s^i_k$. Also, we assume $P^i_{k,k} > 0$ for each $k \in [m_i]$. Let $\pi_{\text{min}}=\min_{i \in \mathcal{N}}\min_{k \in [m_i]} \pi^i_k$. For each $i \in \mathcal{N}$, define the stationary mean service rate of queue $i$ 
\begin{align}\label{eqn:bar_S_i}
    \bar{S}_i = \sum_{k = 1}^{m_i} \pi^i_k s^i_k.
\end{align}
\item[\textbf{A4}]For each $i \in \mathcal{N}$, $k,l \in [m_i]$, define the hitting time of state $s^i_l$, given that the current state is $s^i_k$, as $H^i_{k,l} = \text{inf}\{t > 1: S^i(t) = s^i_l | S^i(1) = s^i_k\}$.
Since $\vec{P}^i$ is finite and irreducible, $H^i_{k,l}$ has finite second moments. Define
$\gamma$ and $\sigma^2$, where
\begin{align}\label{eqn:hitting_time_equation}
    &\gamma = \max_{i \in \mathcal{N}, k,l \in [m_i]}\mathbb{E}\{H^i_{k,l}\},\quad \sigma^2 = \max_{i \in \mathcal{N}, k,l \in [m_i]}\mathbb{E}\{(H^i_{k,l})^2\}.
\end{align}

 \item[\textbf{A5}] Let $\vec{\hat{P}}^i$ denote the multiplicative symmetrization of $\vec{P}^i$~\cite{Tekin2012}. In particular, define $\vec{\hat{P}}^i  = \vec{\tilde{P}}^i\vec{P}^i$, where  $\vec{\tilde{P}}^i$ is defined as $\tilde{P}^i_{k,l} = \pi^i_l P^i_{l,k}/\pi^i_k$
for all $i \in \mathcal{N}$, and $k,l \in [m_i]$. The irreducibility of $\vec{P}^i$ and $P^i_{k,k} > 0$ for each $k \in [m_i]$ implies that $\vec{\hat{P}}^i$ is irreducible. Define $\epsilon_{\text{min}} = \min_{i \in \mathcal{N}} \epsilon^i$, where $\epsilon^i>0$ is the gap between the largest and the second largest eigenvalues of $\vec{\hat{P}}^i$.
\item[\textbf{A6}] The controller knows a constant $\underline{\epsilon}>0$ such that $\underline{\epsilon}\leq\epsilon_{\min}$, where $\epsilon_{\min}$ is defined in Assumption~\textbf{A5}. This represents coarse prior information about the temporal dependence of the service processes, rather than knowledge of their transition matrices or stationary mean service rates. For example, a conservative bound may follow from known restrictions on the admissible transition probabilities. We use $\underline{\epsilon}$ only to choose the algorithm parameters $L$ and $d$, where $L$ is a confidence parameter and $d$ is the forgetting delay.
\end{itemize}
\subsection{Policies}
A general policy chooses the assignment vector $\vec{Y}(t) \in \{0,1\}^n$ satisfying $\sum_{i \in \mathcal{N}} Y_i(t) = 1$, and the admission vector $\vec{A}(t) \in [0,1]^n$ in each time slot $t$. A stationary state-oblivious policy is a policy where the controller samples the queue $i$ with probability $p_i$ and chooses the admission vector $\vec{A}$ independent of the past. We say that the stationary state-oblivious policy $(\vec{A},\vec{p})$ is stabilizing if for each $i \in \mathcal{N}$, we have $A_i \leq p_i\bar{S}_i$, where $\bar{S}_i$ is defined in \eqref{eqn:bar_S_i}.  A stationary state-oblivious stabilizing policy always exists, since
\(\vec{A}=\vec{0}\), together with any \(\vec{p}\in\Delta_n\),
satisfies $A_i \leq p_i\bar{S}_i$. The explicit computation of a stationary stabilizing policy (except the trivial policy of admitting no data every time slot) requires the knowledge of stationary service means. 
\subsection{Deterministic Optimization Problem}
Consider the deterministic optimization problem 
\begin{align}\label{eqn:det_opt_prob}
    &\text{max}_{\vec{A},\vec{p}} \text{ } \phi(\vec{A}) \nonumber\\& \text{ s.t.     }  A_i \leq p_i\bar{S}_i \text{ for each } i \in \mathcal{N}\nonumber\\&\ \ \ \ \ \ 
    \vec{A} \in [0,1]^n,\quad
    \vec{p} \in \Delta_n
\end{align}
The problem is feasible since $\vec{A}=\vec{0}$ satisfies the constraints for any $\vec{p}\in\Delta_n$. Let $\phi^*$ and $(\vec{A}^*,\vec{p}^*)$ denote its optimal value and an optimal solution, respectively. Then $\phi^*$ is the supremum utility achievable by stationary state-oblivious stabilizing policies. The policy $(\vec{A}^*,\vec{p}^*)$ serves only as a comparison benchmark. Our algorithm need not be stationary or state-oblivious and may choose time-varying admission and scheduling vectors subject to the per-slot admission and scheduling constraints. Moreover, the optimization problem~\eqref{eqn:det_opt_prob} defining the comparator uses the true stationary service means, which are unknown to our algorithm. Our algorithm learns from bandit feedback and approaches the benchmark utility $\phi^*$ while maintaining queue stability.
\subsection{Interpretation of the Stationary Benchmark}
The stationary state-oblivious benchmark $(\vec{A}^*,\vec{p}^*)$ is analogous to those considered in~\cite{Tekin2012,gai2011onlinelearningcombinatorialnetwork}. Unlike scalar-reward bandit benchmarks that simply select the arm with the largest stationary mean, the optimal policy may need to randomize among channels to balance their long-term service rates. The benchmark therefore captures the optimal efficiency--fairness tradeoff attainable within the class of stationary state-oblivious policies. In the corresponding i.i.d. setting, this class suffices for optimality because past service observations provide no predictive information about current channel states. However, in the general Markovian setting, the policies that use the transition dynamics to predict channel states and schedule favorable service opportunities may attain utility above the stationary state-oblivious benchmark. Extending our guarantees to such comparators remains an important direction for future work.

Although the benchmark depends only on stationary service means, learning and attaining it under Markovian bandit feedback requires accounting for temporal dependence. Past service observations can predict subsequent channel states, so the expected service conditional on the scheduling history can differ from its stationary mean. Queue backlogs derived from that history can also remain correlated with subsequent service. These dependencies are absent in the corresponding i.i.d. setting and create statistical and queue-control difficulties even when the target is a stationary-mean benchmark. Our simulations in Figure~\ref{fig:rho_comparison} illustrate this distinction: even with stationary service distributions held fixed, increasing temporal dependence of the service process degrades the performance of a naive UCB algorithm that treats service observations as i.i.d., while our algorithm remains close to the benchmark over the tested horizon.

\section{Algorithm}
In this section, we present the UCB-based algorithm, which uses three
parameters: $V$, $d$, and $L$. The parameter $V$ controls the
utility--backlog tradeoff, $d$ specifies a scheduling delay, and $L$
controls the width of the UCB confidence intervals.

In each time slot, the admission decision $\vec{A}(t)$ is given by
\begin{align}\label{eqn:intem_prob_}
\vec{A}(t)
\in
\arg\min_{\vec{A}\in[0,1]^n}
\left\{
-V\phi(\vec{A})
+\sum_{i\in\mathcal{N}}A_iQ_i(t)
\right\}.
\end{align}
This minimization can be performed under Assumption~\textbf{A2}.

Scheduling proceeds in cycles, each consisting of consecutive slots
during which the same queue is served. For $k \in \mathbb{N}$, let $\alpha_k$ denote the time slot in which cycle $k$ begins, where we use $\alpha_1 = 1$. Each queue $i$ is assigned a designated
regeneration state $s^i\in\mathcal{S}_i$.
The first $n$ cycles are used to assign the designated regeneration states for the queues $1,\ldots,n$ in order.
Subsequent cycles use a scheduling rule based on indices
$\operatorname{UCB}_i(t)$, one for each queue $i\in\mathcal{N}$.
Here $\operatorname{UCB}_i(t)$ is an upper confidence bound on $\bar{S}_i$ computed using observations available through slot $t$, as described in
Section~\ref{sec:ucb_index}.

The scheduling procedure is described below, with detailed
pseudocode in Appendix~\ref{app:algorithm}.

\noindent
\textbf{System initialization}
\begin{itemize}
    \item In cycle $k\in\{1,\dots,n\}$, serve queue $k$ and designate
    its first observed state as $s^k$.
    \item Continue serving queue $k$ until $s^k$ is observed again,
    then serve it for $d$ additional slots before ending the cycle.
\end{itemize}

\noindent
\textbf{Main operation}
\begin{itemize}
\item During each cycle $k\geq n+1$, repeatedly serve the selected
queue $y_k$ until its regeneration state $s^{y_k}$ has appeared twice within
that cycle. The queue-selection rule is given below.

\item Let $\beta_k$ denote the slot of the second appearance of $s^{y_k}$.
At the beginning of slot $\beta_k+1$, select the queue for
cycle $k+1$ using
\begin{align}\label{eqn:y_k_dis}
y_{k+1}\in\arg\max_{i\in\mathcal N}
\operatorname{UCB}_i(\beta_k)Q_i(\beta_k+1),
\end{align}
with ties broken according to a fixed rule.
The same rule selects $y_{n+1}$ after the second appearance
of $s^n$ in the $n$-th cycle (final initialization cycle).

\item Continue serving queue $y_k$ for $d$ additional slots
before starting cycle $k+1$. Thus,
$\alpha_{k+1}=\beta_k+d+1$, and the queue selection for the next cycle occurs
$d$ slots before it begins.
\end{itemize}

\begin{figure}[H]
    \centering
    \includegraphics[width=0.9\linewidth,trim={0 5cm 0 0},]{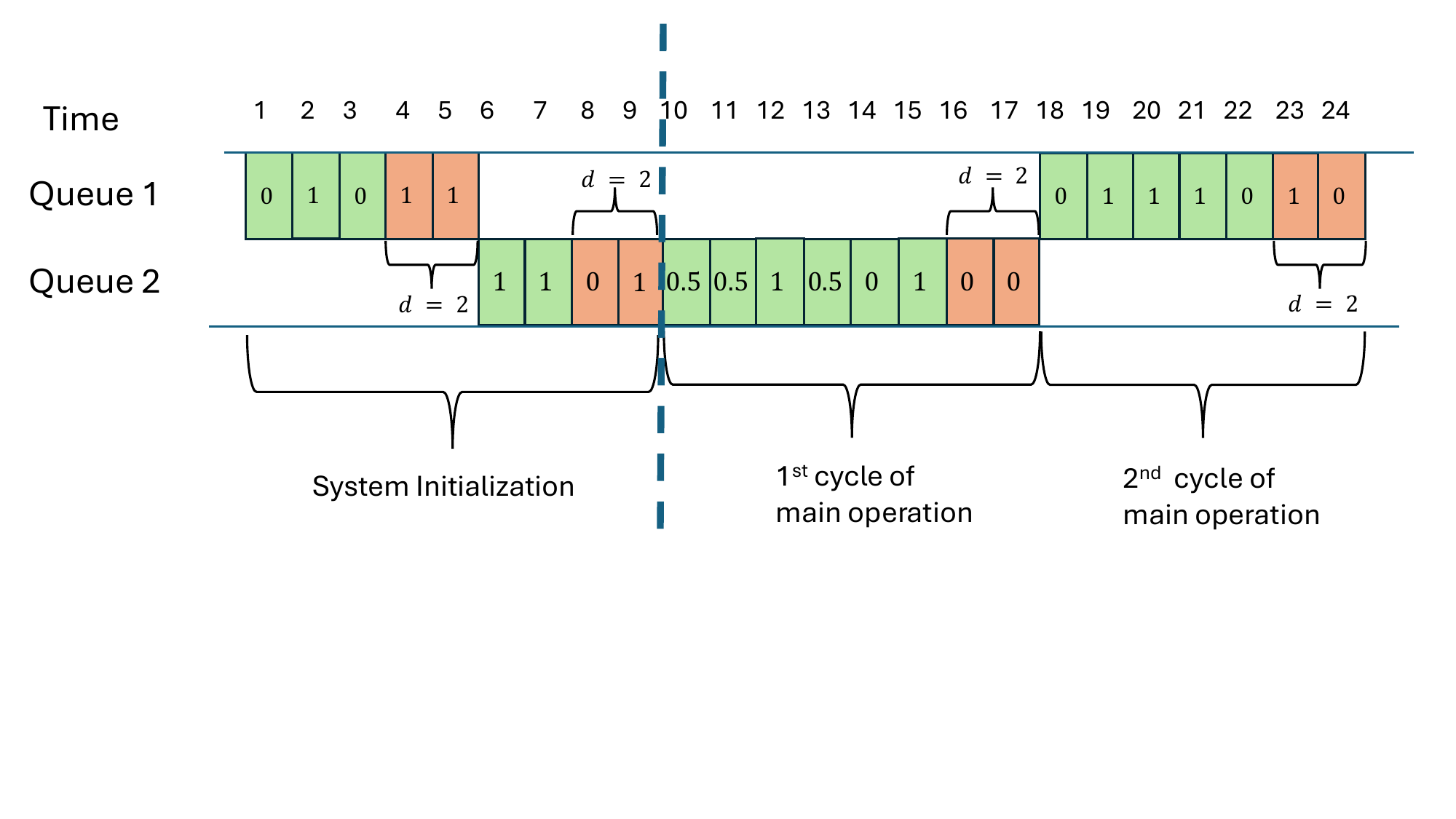}
    \caption{Example operation with $n=2$ and $d=2$. The numbers in the boxes show the observed service states of the scheduled queues.
System initialization occupies slots $1$--$9$ and designates regeneration
states $s^1=0$ and $s^2=1$. Orange boxes mark the $d=2$
additional service slots at the end of each cycle.
At the beginning of slot $8$, queue 2 is selected for the first
cycle of main operation using the UCB-based rule~\eqref{eqn:y_k_dis}.
This cycle begins in slot $10$.
Within this cycle, its regeneration state $1$ first appears in
slot $12$ and appears again in slot $15$, so service continues
through slot $17$.
At the beginning of slot $16$, queue 1 is selected for the
next cycle, which begins in slot $18$.}
    \label{fig:ex_operation}
\end{figure}

Figure~\ref{fig:ex_operation} denotes an example operation of the Algorithm, with $n=2$, and $d=2$.
\subsection{Computation of the UCB indices} \label{sec:ucb_index}
To specify computation of the UCB indices,
we divide each cycle into three phases:
\begin{itemize}
    \item Phase~1 (Ph1) consists of the slots before the first
    appearance of the scheduled queue's regeneration state.
    Notice that this phase is empty during the first $n$ cycles (system initialization).
    \item Phase~2 (Ph2) includes the first appearance of the regeneration state and all
    subsequent slots up to, but excluding, the second appearance.
    These observations form one complete regenerative tour.
    \item Phase~3 (Ph3) consists of the second appearance and
    the following $d$ additional slots, for a total of $d+1$ slots.
\end{itemize}
Only Ph2 observations are used to compute the UCB indices.
Let $N_i(t)$ denote the number of Ph2 time slots in which queue $i$ is assigned through slot $t$, and define
\begin{align}
N(t)=\sum_{i\in\mathcal{N}}N_i(t).
\end{align}
Let $\widetilde{S}_i(\tau)$ denote the $\tau$-th Ph2 service observation collected from queue $i$. For every $i\in\mathcal{N}$ and $t\in \mathbb{N}$, define
\begin{align}\label{eqn:ucb_term_}
    &\hat{S}_{i}(t) = \begin{cases}
        \frac{\sum_{\tau = 1}^{N_i(t)} \tilde{S}_i(\tau)}{N_i(t)} & \text{ if } N_i(t) \geq 1  \\
        0 & \text{ otherwise}
    \end{cases},\quad f_{i}(t) =\begin{cases}
        \sqrt{\frac{L\log\left(N(t)\right)}{N_i(t)}} & \text{ if } N_i(t) \geq 1\\
        1 & \text{ otherwise}
    \end{cases}\nonumber\\&\text{UCB}_{i}(t) = \min\{1,\hat{S}_{i}(t)+ f_{i}(t)\}
\end{align}
\subsection{Use of AI tools in method development}
Our initial regenerative UCB analysis yielded an $\mathcal{O}(H^{-1/3})$ utility gap and an $\mathcal{O}(H^{2/3})$ queue bound. To explore improvements to these rates, we used ChatGPT (OpenAI, GPT-6 Astra). The tool directed us to the delayed action implementation in~\cite{Khaleghi2025} and suggested adapting it to our regenerative, queue-aware scheduling algorithm. A related temporal-separation technique appears in~\cite{neely-maximal-bursty-ton}, which introduces a $T$-slot time shift in a Lyapunov drift expression to control temporal correlations. We incorporated a $d$-slot separation between selecting a queue and beginning its service and developed the analysis for the present model, obtaining the $\mathcal{O}(\log(H)/\sqrt{H})$ utility gap and $\mathcal{O}(\sqrt{H})$ queue bound in Theorem~\ref{theorem:final_bound_2_}.

\section{Performance of the Algorithm}
We first present the key steps of the analysis and explain how
they differ from the i.i.d.\ setting in Section~\ref{sec:analysis}.
We then state the performance guarantees in
Section~\ref{sec:perf_thm} and prove them in Section~\ref{sec:proof}.
\subsection{Key Steps of the Analysis}\label{sec:analysis}
This section outlines the key steps of our analysis. The detailed analysis is deferred to Section~\ref{sec:proof}.
First, the admission rule~\eqref{eqn:intem_prob_} and the queueing
equation~\eqref{eqn:queue_eqn_2} yield the deterministic bound
$Q_i(t)\leq BV+1$ for every $i\in\mathcal{N}$ and $t\in\mathbb{N}$, where $B$ denotes the supergradient bound defined in Assumption~\textbf{A1}.
This bound is proved in Lemma~\ref{lemma:det_queue_bnd}.

For the utility guarantee, as in classical Lyapunov optimization, our analysis begins by bounding the drift over a control interval. For each time slot $t \in \mathbb{N}$, cycle $k \in \mathbb{N}$ and queue $i \in \mathcal{N}$, let us define 
\begin{align}\label{eqn:main_nots}
&\Delta(t) = \frac{1}{2}\|\vec Q(t+1)\|_2^2-\frac{1}{2}\|\vec Q(t)\|_2^2 \text{ (drift during time slot $t$)}\\&
    \alpha_k = \text{ first time slot of the $k$-th cycle}\\
    &c(t) =  \text{the cycle to which time-slot $t$ belongs} \\
    &W_i(t) = \begin{cases}
        Q_i(\alpha_{c(t)}-d) & \text{ if } c(t) > 1\\
        0 & \text{ otherwise } 
    \end{cases} \text{ for all } i \in \mathcal{N}\label{eqn:main_nots_w_it}
\end{align}
For all $i \in \mathcal{N}$, a standard quadratic-drift calculation gives
\begin{align}\label{eqn:first_ineq}
    &Q^2_i(t+1) \leq \left[Q_i(t)+A_i(t) -  S_i(t)Y_i(t)\right]^2 \nonumber\\& \leq Q^2_i(t) + A^2_i(t) + S^2_i(t)Y^2_i(t) + 2Q_i(t)\left[A_i(t)- S_i(t)Y_i(t)\right] \nonumber\\& \leq_{(a)} Q^2_i(t) + 2 +2Q_i(t)\left[A_i(t)- S_i(t)Y_i(t)\right]\nonumber\\& = Q^2_i(t) + 2 +2Q_i(t)\left[A_i(t)- \bar{S}_iY_i(t)\right]+2[Q_i(t)-W_i(t)]Y_i(t)[\bar{S}_i - S_i(t)]\nonumber\\& \ \ \ \ +2W_i(t)Y_i(t)[\bar{S}_i - S_i(t)],
\end{align} 
where the first inequality uses $\max^2\{x,0\} \leq x^2$ for $x \in \mathbb{R}$, and (a) uses
$A_i(t),S_i(t),Y_i(t)\in[0,1]$.
In the i.i.d.\ setting, conditional on the available history
and the admission and scheduling decisions made before
observing the current service states, the expected service
of queue $i$ equals $\bar{S}_i$. Thus, $S_i(t)$ can be replaced by
$\bar{S}_i$ when taking the conditional expectation of
$Q_i(t)[A_i(t)-S_i(t)Y_i(t)]$.
Under Markovian dynamics, this conditional service mean
can differ from $\bar{S}_i$, so the same replacement
is generally invalid. This is the main intuition behind the last equality step. In particular, we can control the remaining two error terms, since we have $|Q_i(t)-W_i(t)|\leq |t-\alpha_{c(t)}+d|$ (this follows from the definition of $W_i(t)$ in \eqref{eqn:main_nots_w_it} combined with the fact that $|Q_i(t_1) - Q_i(t_2)| \leq |t_1 - t_2|$) and the delayed scheduling decision implementation allows us to control the expectation of the term $W_i(t)Y_i(t)[\bar{S}_i - S_i(t)]$.

Using the bound $|Q_i(t)-W_i(t)|\leq |t-\alpha_{c(t)}+d|$ in~\eqref{eqn:first_ineq}, summing over $i \in \mathcal{N}$, and rearranging gives
\begin{align}\label{eq:roadmap_drift}
    &\Delta(t)\leq n + \sum_{i \in \mathcal{N}}Q_i(t)\left[A_i(t)- \bar{S}_iY_i(t)\right] + n(t-\alpha_{c(t)}+d) + \mathcal{M}(t)
\end{align}
where $\mathcal{M}(t) = \sum_{i \in \mathcal{N}}W_i(t)Y_i(t)[\bar{S}_i - S_i(t)]$. Subtracting the per-slot utility penalty from~\eqref{eq:roadmap_drift} yields
\begin{align}\label{eq:roadmap_dpp}
\Delta(t)
-
V\phi(\vec A(t))\leq 
n -V\phi(\vec{A}(t)) +\sum_{i \in \mathcal{N}}Q_i(t)[A_i(t)-\bar{S}_iY_i(t)] +n(t-\alpha_{c(t)}+d)  + \mathcal{M}(t)                   
\end{align}
The next step compares the decisions of the Algorithm with the optimal stationary state-oblivious policy $(\vec A^*,\vec p^*)$. 
For $k \geq n+1$, define the good event
$$
\Omega_k
=
\left\{
\mathrm{UCB}_i(\alpha_k-d-1)-2f_i(\alpha_k-d-1)
\leq \bar S_i
\leq \mathrm{UCB}_i(\alpha_k-d-1),
\quad \forall i\in\mathcal N
\right\}.
$$
Also, define $R(t) = \mathbbm{1}\{ \text{time slot $t$ belongs to a main operation cycle} \}$. Hence $R(t) = \mathbbm{1}\{c(t) \geq n+1\}$.
The admission and scheduling decisions satisfy, for each
$t\in\mathbb{N}$,
\begin{align}
&-V\phi(\vec A(t))
+
\sum_{i\in\mathcal N}
Q_i(t)\bigl[A_i(t)-\bar S_iY_i(t)\bigr] 
\nonumber\\&\leq
-V\phi^*
+ \sum_{i \in \mathcal{N}} p_i^* \bar{S}_iQ_i(t)[1-R(t)\mathbbm{1}\{\Omega_{c(t)}\}] +2 \sum_{i \in \mathcal{N}} f_i(\alpha_{c(t)}-d-1)Y_i(t)W_i(t) + 2n(t-\alpha_{c(t)}+d) \nonumber                         
\end{align}
To establish this, we use the definition of the good event $\Omega_{c(t)}$, $|Q_i(t_1) - Q_i(t_2)| \leq |t_1 - t_2|$, together with the optimality of the admission decision $\vec{A}(t)$ and the scheduling decision $\vec{Y}(t)$ as specified in~\eqref{eqn:intem_prob_} and~\eqref{eqn:y_k_dis}. In particular, we use that if $R(t) = 1$, the queue assigned in time slot $t$ is $y(t) \in \arg\max_{i \in \mathcal{N}} W_i(t)\text{UCB}_i(\alpha_{c(t)}-d-1)$. This follows from the queue scheduling decision~\eqref{eqn:y_k_dis}. We also use the feasibility of $(\vec{A}^*,\vec{p}^*)$ in the deterministic optimization problem \eqref{eqn:det_opt_prob}. Combining the above inequality with~\eqref{eq:roadmap_dpp} we have 
\begin{align}\label{eq:roadmap_comparison}
&\Delta(t)
-
V\phi(\vec A(t)) \leq 
n-V\phi^*
+ (BV+1)\left[1-R(t)\mathbbm{1}\{\Omega_{c(t)}\} +2\sum_{i \in \mathcal{N}} f_i(\alpha_{c(t)}-d-1)Y_i(t)R(t)\right]\nonumber\\&\ \ \ \  + 3n(t-\alpha_{c(t)}+d)  + \mathcal{M}(t)                                     
\end{align}
Summing the above for $t \in [1:H]$ and using $\vec{Q}(1) = \vec{0}$, and taking expectations, we have
\begin{align}\label{eq:roadmap_comparison_}
   &VH\phi^* -  V\sum_{t=1}^H\mathbb{E}\{\phi(\vec A(t))\} \nonumber\
\\&\leq 
nH+ (BV+1)\sum_{t=1}^H\mathbb{E}\{[1-R(t)\mathbbm{1}\{\Omega_{c(t)}\}]\} +2(BV+1)\sum_{t=1}^H \sum_{i \in \mathcal{N}} \mathbb{E}\{f_i(\alpha_{c(t)}-d-1)Y_i(t)R(t)\}\nonumber\\&\ \ \ \  + 3n\sum_{t=1}^H\mathbb{E}\{(t-\alpha_{c(t)}+d)\}  +\sum_{t=1}^H \mathbb{E}\{\mathcal{M}(t)\}  
\end{align}
 It remains to control the four error sources in this comparison. First, Lemma~\ref{lemma:Omega_event_lemma} uses concentration inequalities for finite-state Markov chains~\cite{FanJiangSun2021} to bound the probability of the failure event $\Omega_k^c$, which is used to bound $\sum_{t=1}^H\mathbb{E}\{[1-R(t)\mathbbm{1}\{\Omega_{c(t)}\}]\}$ in Lemma~\ref{lemma:1_r_t_omega}. Second, the cumulative confidence-width term coming from the $\sum_{t=1}^H \sum_{i \in \mathcal{N}}\mathbb{E} \{f_i(\alpha_{c(t)}-d-1)Y_i(t)R(t)\}$ term in~\eqref{eq:roadmap_comparison_} is bounded in Lemma~\ref{lemma:UCB_cross_term}. Third, the term $\sum_{t=1}^H\mathbb{E}\{(t-\alpha_{c(t)}+d)\}$ is bounded in Lemma~\ref{lemma:time_gap_sq}. 
 
 Finally, Lemma~\ref{lemma:markov_cross_lemma} controls the Markovian fluctuation $\sum_{t=1}^H \mathbb{E}\{\mathcal{M}(t)\}$. This is where the delay of $d$ time slots in implementing a scheduling decision is useful. Delayed action implementation was previously explored for restless
linear bandits in~\cite{Khaleghi2025}, while a related time-shift
technique was used in the Lyapunov analysis of scheduling with
Markov-modulated arrivals in~\cite{neely-maximal-bursty-ton}. In particular, for each $t \geq d+1$, it can be shown that $W_i(t)Y_i(t)$ is $\mathcal{H}(t-d)$ measurable (Lemma~\ref{lemma:w_t_q_t}-4), where $\mathcal{H}(t)$ denotes the system history immediately before the decision in slot $t$. Also, $\mathbb{E}\{\bar{S}_i - S_i(t)|\mathcal{H}(t-d)\}$ decays exponentially with $d$ under our Markov-chain assumptions. Hence $\mathbb{E}\{\mathcal{M}(t)\}$ decays exponentially with $d$.
\subsection{Performance Guarantees}
\label{sec:perf_thm}
We have the following theorem that establishes the performance bound of the Algorithm.
\begin{theorem}\label{theorem:final_bound_2_}
    Given $H \in \mathbb{N}$, $d \in \{1,2,\dots,H\}$, $V>0$, and $L$ such that  $L \geq  \frac{2 \kappa}{\underline{\epsilon}}$, with $\kappa >3$ (Choosing such an $L$ is possible due to Assumption~\textbf{A6}), we have that the decisions $\vec{A}(t),\vec{Y}(t)$ of the Algorithm satisfy
   \begin{align}
&\phi^*- \mathbb{E}\left\{\phi\left( \frac{1}{H}\sum_{t=1}^H\vec{A}(t)\right)\right\}\leq
    \mathcal{O}\left(\frac{d}{H}+\left(1+\frac{1}{V}\right)\sqrt{\frac{dL\log(H)}{H}}+\frac{d}{V}+\left(1+\frac{1}{V}\right)\exp\left( \frac{-\underline{\epsilon}(d+1)}{2}\right)\right)\nonumber
\end{align}
where $\mathcal{O}$ hides the dependence on all terms except $H, V, d, L$. The exact upper bound is given in \eqref{eqn:full}. The same upper bound applies to $\phi^*- \phi\left(\frac{1}{H}\sum_{t=1}^H\mathbb{E}\left\{\vec{A}(t)\right\}\right) $ due to concavity of $\phi$. 
    Also, we have
    \begin{align}\label{eqn:BV+1}
        Q_i(t) \leq BV+1 \text{ for all } t \in \{1,2,\dots\},
    \end{align}
    for each $i \in \mathcal{N}$. In particular, for $H \geq 2$, fixing $\kappa>3$ and choosing $L = \frac{2 \kappa }{\underline{\epsilon}}$, $V = \sqrt{H}$, and $d = \min\{H,\lceil \log(H)/\underline{\epsilon}\rceil\}$, we have
    \begin{align}\label{eqn:specific}
         &\phi^*- \mathbb{E}\left\{\phi\left(\frac{1}{H}\sum_{t=1}^H \vec{A}(t)\right)\right\} \leq \mathcal{O}\left(\frac{\log(H)}{\sqrt{H}}\right) \text{ and } Q_i(t) = \mathcal{O}(\sqrt{H})
    \end{align}
    where $\mathcal{O}$ hides the dependence on all terms except $H$ in \eqref{eqn:specific}.
\end{theorem}
\begin{remark}[Interpretation of the queue bound]
For any fixed choice of the algorithm parameters, the bound in~\eqref{eqn:BV+1}
holds for all $t\geq 1$. Consequently, for each $i\in\mathcal N$, $0\leq \frac{\mathbb E[Q_i(T)]}{T}
\leq \frac{BV+1}{T}\longrightarrow 0$ as $T\to\infty$.
Thus, each fixed-parameter policy is mean-rate stable in the sense
defined in Section 2. With the horizon-dependent choice $V=\sqrt H$ used in~\eqref{eqn:specific},
the same bound also yields $\frac{Q_i(H)}{H}
\leq \frac{B\sqrt H+1}{H}
=O(H^{-1/2})$.
This estimate describes terminal backlog across the family of
policies indexed by $H$.
\end{remark}
Next, we have the following corollary, that focuses on the departure utility achieved by Algorithm~\ref{algo:81}.
\begin{corollary}\label{corr:dep_util}
For queue $i$, define $D_i(t)
=
\min\{Q_i(t)+A_i(t),Y_i(t)S_i(t)\}$ (traffic that departs during time slot $t$), and let $\vec{D}(t)
=[D_1(t),\ldots,D_n(t)]$.
Under the Algorithm, with the same $V,L,d$ parameter tunings used for \eqref{eqn:specific}, we have
$\mathbb{E}\left\{\phi\left(
\left[\sum_{t=1}^{H}
\vec{D}(t)\right]/H
\right)\right\}
\geq
\phi^*-\mathcal{O}\left(\log(H)/\sqrt{H}\right)$.
\end{corollary}

\begin{proof}
See Appendix~\ref{app:dep_utility}.
\end{proof}

\begin{remark}
Consider two queues with independent i.i.d.\ Bernoulli service
processes of unknown means $\mu_1,\mu_2\in(0,1)$, and let
$\phi(\mathbf{x})=x_1+x_2$. These processes are special cases of our
Markov model: each transition matrix has two identical rows. The
stationary state-oblivious benchmark is
$\phi^*=\mu_*:=\max\{\mu_1,\mu_2\}$. If $y(t)$ is the queue scheduled in
slot $t$, then $\sum_{i \in \mathcal{N}} D_i(t)\leq S_{y(t)}(t)$, so any policy satisfies
\[
\phi^*-
\mathbb{E}\!\left[\phi\!\left(\frac{1}{H}
\sum_{t=1}^H\vec{D}(t)\right)\right]
\geq
\frac{1}{H}\mathbb{E}\!\left[
\sum_{t=1}^H(\mu_*-\mu_{y(t)})\right].
\]
The right-hand side is the expected regret of a two-armed Bernoulli
bandit divided by $H$. Its worst-case lower bound is
$\Omega(H^{-1/2})$~\cite{lattimore_szepesvári_2020}. Thus, the dependence on $H$ in Corollary 1 is
optimal up to a logarithmic factor.
\end{remark}
\subsection{Proof of Theorem~\ref{theorem:final_bound_2_}}\label{sec:proof}
The following lemma directly establishes the bound on the queues~\eqref{eqn:BV+1} stated in Theorem~\ref{theorem:final_bound_2_}. We state it as a preliminary lemma, since it is used in the proof of the utility guarantee of Theorem~\ref{theorem:final_bound_2_}.
 \begin{lemma}\label{lemma:det_queue_bnd}
For each $i \in \mathcal{N}$ and $t \in \{1,2,\dots\}$, we have $Q_i(t) \leq BV+1$.
\begin{proof}
See Appendix~\ref{app:det_queue_bnd}.
\end{proof}
\end{lemma}

For each $k \in \{n+1,n+2,\dots\}$, we define the \emph{good event} $\Omega_k$, where
\begin{align}\label{eqn:Omega_k}
    \Omega_k =
        \left\{ \bar{S}_i \in [\text{UCB}_i(\alpha_k-d-1) - 2f_i(\alpha_k-d-1),\text{UCB}_i(\alpha_k-d-1)]: \forall i \in \mathcal{N}\right\}.
\end{align}
We establish that the event $ \Omega_k $ occurs with high probability. To prove this, we exploit the regenerative structure of the
Phase~2 observations. For each queue $i$, recall that $\tilde{S}_i(\tau)$
is the $\tau$-th Phase~2 service observation collected from queue
$i$, with these observations concatenated across cycles.
Since each Phase~2 segment is a complete regenerative tour and each
return time to the regeneration state $s^i$ is a stopping time, the
strong Markov property implies that the concatenated sequence
$\{\tilde{S}_i(\tau):\tau\in\mathbb{N}\}$ has the same law as a
trajectory of the original chain. Thus, it is a Markov chain with
transition matrix $\vec{P}^{\,i}$ and invariant distribution
$\vec{\pi}^{\,i}$. Below we state the lemma. The proof is given in Appendix~\ref{app:Omega_event_lemma}.
\begin{lemma}\label{lemma:Omega_event_lemma}
Assume $L \geq \frac{2 \kappa}{\underline{\epsilon}}$, with $\kappa>2$. For each $k \in \{n+2,\dots\}$, we have $\mathbb{P}\{\Omega^c_{k}\} \leq  \frac{2n}{\pi_{\text{min}}(\kappa-2)(k-2)^{\kappa-2}}$.

\begin{proof}
See Appendix~\ref{app:Omega_event_lemma}.
\end{proof}
\end{lemma}

For $t,k \in \mathbb{N}$ and $i \in \mathcal{N}$, we define some notation that will be useful throughout the analysis. Let $\mathcal{H}(t)$ denote the full-history
sigma-field available immediately before the decisions in slot $t$:
\begin{align}\label{eqn:history_}
\mathcal{H}(t)
=
\sigma\Big(
\vec{S}(1),\ldots,\vec{S}(t-1),
\vec{Y}(1),\ldots,\vec{Y}(t-1),
\vec{A}(1),\ldots,\vec{A}(t-1)
\Big).
\end{align}
This is an analytical filtration and is generally larger than the
controller's observed history, since it contains the complete service
vectors $\vec{S}(\tau)$. In particular, $\vec{Q}(t)$ and all decisions
made before slot $t$ are $\mathcal{H}(t)$-measurable. Define the drift $\Delta(t)$ as
\begin{align}
    \Delta(t) = \frac{1}{2}\lVert \vec{Q}(t+1)\rVert^2 - \frac{1}{2}\lVert \vec{Q}(t)\rVert^2\nonumber
\end{align}
Also, let 
\begin{align}
    &\alpha_k = \text{ first time slot of the $k$-th cycle for each $k \in \mathbb{N}$}\\
    &c(t) =  \text{the cycle to which time-slot $t$ belongs} \\
    &W_i(t) = \begin{cases}
        Q_i(\alpha_{c(t)}-d) & \text{ if } c(t) > 1\\
        0 & \text{ otherwise } 
    \end{cases} \text{ for all } i \in \mathcal{N}\\
    &R(t) = \mathbbm{1}\{ \text{time slot $t$ belongs to a main operation cycle} \}
\end{align}
We have the following preliminary lemma.
\begin{lemma}\label{lemma:w_t_q_t}
For $t,k \in \mathbb{N}$, $i\in \mathcal{N}$, we have the following:
\begin{enumerate}
\item We have $\mathbb{E}\{\alpha_{k+1} - \alpha_k|\mathcal{H}(\alpha_k)\} \leq 2\gamma+d$.
\item We have $\mathbb{E}\{(\alpha_{k+1} - \alpha_k)^2|\mathcal{H}(\alpha_k)\} \leq 4\sigma^2+4\gamma d+2d^2$.
\item We have $|Q_i(t) - W_i(t)| \leq t - \alpha_{c(t)} + d$.
\item \textbf{Delayed Measurability: }
If $t \geq d+1$, we have that $\vec{Y}(t)$ and $W_i(t)$ are $\mathcal{H}(t-d)$-measurable.
\end{enumerate}
\begin{proof}
See Appendix~\ref{app:w_t_q_t}.
\end{proof}
\end{lemma}

\begin{lemma}\label{lemma:drift_lemma__}
We have for each $t \in \mathbb{N}$
\begin{align}\label{eqn:drift_bnd}
    \Delta(t)&\leq n+ \sum_{i \in \mathcal{N}}Q_i(t)\left[A_i(t)- \bar{S}_iY_i(t)\right] +n(t-\alpha_{c(t)}+d) + \sum_{i \in \mathcal{N}}W_i(t)Y_i(t)[\bar{S}_i - S_i(t)]
\end{align}
\begin{proof}
The result follows by applying a standard quadratic Lyapunov drift argument to the queue dynamics in~\eqref{eqn:queue_eqn_2}. A complete proof is provided in Appendix~\ref{app:drift_lemma__}.
 \end{proof}
 \end{lemma}
 Now, we add the penalty term $-V\phi(\vec{A}(t))$ to the above drift inequality. This gives
\begin{align}\label{eqn:drift_plus_penalty}
    \Delta(t)-V\phi(\vec{A}(t))&\leq n-V\phi(\vec{A}(t))+ \sum_{i \in \mathcal{N}}Q_i(t)\left[A_i(t)- \bar{S}_iY_i(t)\right] +n(t-\alpha_{c(t)}+d)\nonumber\\&\ \ \ \ \  + \sum_{i \in \mathcal{N}}W_i(t)Y_i(t)[\bar{S}_i - S_i(t)]
\end{align}
The following lemma focuses on bounding the term $-V\phi(\vec{A}(t))+ \sum_{i \in \mathcal{N}}Q_i(t)\left[A_i(t)- \bar{S}_iY_i(t)\right]$ above.
\begin{lemma}\label{lemma:penalty_bound}
    We have that for each $t \in \mathbb{N}$
    \begin{align}
        &-V\phi(\vec{A}(t))+ \sum_{i \in \mathcal{N}}Q_i(t)\left[A_i(t)- \bar{S}_iY_i(t)\right] \nonumber\\&\leq -V\phi^*+(BV+1)[1-R(t)\mathbbm{1}\{\Omega_{c(t)}\}] +2(BV+1)\sum_{i \in \mathcal{N}}f_i(\alpha_{c(t)} -d- 1)Y_i(t)R(t) \nonumber\\&\ \ \ \ + 2 n(t - \alpha_{c(t)} + d)
    \end{align}
\begin{proof}
First, notice that given a $t \in \mathbb{N}$ that satisfies $R(t) = 1$ and $\Omega_{c(t)}$ is true, we have
\begin{align}
    &\sum_{i \in \mathcal{N}}\bar{S}_iY_i(t)Q_i(t)  \geq_{(a)} \sum_{i \in \mathcal{N}}\bar{S}_iY_i(t)W_i(t) - n(t - \alpha_{c(t)} + d)\nonumber\\& \geq_{(b)} \sum_{i \in \mathcal{N}}\text{UCB}_i(\alpha_{c(t)} -d- 1)Y_i(t)W_i(t) -2\sum_{i \in \mathcal{N}}f_i(\alpha_{c(t)} -d- 1)Y_i(t)W_i(t)-  n(t - \alpha_{c(t)} + d)\nonumber\\& \geq_{(c)} \sum_{i \in \mathcal{N}}p_i^*\text{UCB}_i(\alpha_{c(t)} -d- 1)W_i(t) -2\sum_{i \in \mathcal{N}}f_i(\alpha_{c(t)} -d- 1)Y_i(t)W_i(t)-n(t - \alpha_{c(t)} + d)\nonumber\\& \geq_{(d)} \sum_{i \in \mathcal{N}}p_i^*\bar{S}_iW_i(t) -2\sum_{i \in \mathcal{N}}f_i(\alpha_{c(t)} -d- 1)Y_i(t)W_i(t)- n(t - \alpha_{c(t)} + d)\nonumber\\& \geq_{(e)} \sum_{i \in \mathcal{N}}p_i^*\bar{S}_iQ_i(t) -2\sum_{i \in \mathcal{N}}f_i(\alpha_{c(t)} -d- 1)Y_i(t)W_i(t)- 2 n(t - \alpha_{c(t)} + d)
\end{align}
where (a) follows from Lemma~\ref{lemma:w_t_q_t}-3, and $\bar{S}_iY_i(t) \in [0,1]$, (b) uses the definition of \emph{good event} in \eqref{eqn:Omega_k} along with $Y_i(t)W_i(t) \geq 0$, (c) uses the optimality of the scheduling decision $\vec{Y}(t)$ in \eqref{eqn:y_k_dis}, (d) uses the definition of \emph{good event} in \eqref{eqn:Omega_k} along with $Y_i(t)W_i(t) \geq 0$, and (e) replaces the $W_i(t)$ of the first term by using $Q_i(t)$ using Lemma~\ref{lemma:w_t_q_t}-3, and $\bar{S}_ip_i^* \in [0,1]$. Hence, we have for all $t \in \mathbb{N}$
\begin{align}\label{eqn:11}
    &\sum_{i \in \mathcal{N}}\bar{S}_iY_i(t)Q_i(t) = \sum_{i \in \mathcal{N}}\bar{S}_iY_i(t)Q_i(t)R(t)\mathbbm{1}\{\Omega_{c(t)}\}+\sum_{i \in \mathcal{N}}\bar{S}_iY_i(t)Q_i(t)[1-R(t)\mathbbm{1}\{\Omega_{c(t)}\}] \nonumber\\& \geq \sum_{i \in \mathcal{N}}p_i^*\bar{S}_iQ_i(t)R(t)\mathbbm{1}\{\Omega_{c(t)}\} -2\sum_{i \in \mathcal{N}}f_i(\alpha_{c(t)} -d- 1)Y_i(t)W_i(t)R(t)\mathbbm{1}\{\Omega_{c(t)}\}\nonumber\\&\ \ \ \ - 2 n(t - \alpha_{c(t)} + d)R(t)\mathbbm{1}\{\Omega_{c(t)}\}  \nonumber\\& = \sum_{i \in \mathcal{N}}p_i^*\bar{S}_iQ_i(t)-\sum_{i \in \mathcal{N}}p_i^*\bar{S}_iQ_i(t)[1-R(t)\mathbbm{1}\{\Omega_{c(t)}\}]\nonumber\\&\ \ \ \  -2\sum_{i \in \mathcal{N}}f_i(\alpha_{c(t)} -d- 1)Y_i(t)W_i(t)R(t)\mathbbm{1}\{\Omega_{c(t)}\}- 2 n(t - \alpha_{c(t)} + d)R(t)\mathbbm{1}\{\Omega_{c(t)}\}\nonumber\\& \geq \sum_{i \in \mathcal{N}}p_i^*\bar{S}_iQ_i(t)-(BV+1)[1-R(t)\mathbbm{1}\{\Omega_{c(t)}\}] -2(BV+1)\sum_{i \in \mathcal{N}}f_i(\alpha_{c(t)} -d- 1)Y_i(t)R(t)\nonumber\\&\ \ \ \ - 2 n(t - \alpha_{c(t)} + d)
\end{align}
where the last inequality uses Lemma~\ref{lemma:det_queue_bnd} along with $\bar{S}_i,Y_i(t), R(t),\mathbbm{1}\{\Omega_{c(t)}\} \in [0,1]$ and $\sum_i p_i^* = 1$.

Next, notice that from the optimality of $\vec{A}(t)$ in \eqref{eqn:intem_prob_} we have for each $t \in \mathbb{N}$
\begin{align}\label{eqn:12}
    -V\phi(\vec{A}(t)) + \sum_{i \in \mathcal{N}} Q_i(t)A_i(t) \leq -V\phi(\vec{A^*}) + \sum_{i \in \mathcal{N}}Q_i(t)A_i^*.
\end{align}
Combining \eqref{eqn:11} and \eqref{eqn:12}, we have 
\begin{align}
    &-V\phi(\vec{A}(t)) + \sum_{i \in \mathcal{N}} Q_i(t)[A_i(t)-\bar{S}_iY_i(t)]\nonumber\\& \leq -V\phi(\vec{A^*}) + \sum_{i \in \mathcal{N}}Q_i(t)[A_i^*-p_i^*\bar{S}_i]+(BV+1)[1-R(t)\mathbbm{1}\{\Omega_{c(t)}\}] \nonumber\\&\ \ \ \ +2(BV+1)\sum_{i \in \mathcal{N}}f_i(\alpha_{c(t)} -d- 1)Y_i(t)R(t) +2 n(t - \alpha_{c(t)} + d)\nonumber\\& \leq -V\phi^*+(BV+1)[1-R(t)\mathbbm{1}\{\Omega_{c(t)}\}] +2(BV+1)\sum_{i \in \mathcal{N}}f_i(\alpha_{c(t)} -d- 1)Y_i(t)R(t) \nonumber\\&\ \ \ \ + 2 n(t - \alpha_{c(t)} + d)
\end{align}
where the last inequality uses $A_i^* \leq p_i^*\bar{S}_i$, which follows due to the feasibility of $(\vec{A}^*,\vec{p}^*)$ for \eqref{eqn:det_opt_prob}.
 \end{proof}
 \end{lemma}
 Now, we use Lemma~\ref{lemma:penalty_bound} in \eqref{eqn:drift_plus_penalty} to obtain
 \begin{align}
     &\Delta(t)-V\phi(\vec{A}(t))\nonumber\\&\leq n-V\phi^*+(BV+1)[1-R(t)\mathbbm{1}\{\Omega_{c(t)}\}] +2(BV+1)\sum_{i \in \mathcal{N}}f_i(\alpha_{c(t)} -d- 1)Y_i(t)R(t) \nonumber\\&\ \ \ \ + 3n(t - \alpha_{c(t)} + d) + \sum_{i \in \mathcal{N}}W_i(t)Y_i(t)[\bar{S}_i - S_i(t)]
 \end{align}
Now, we sum the above for $t \in [1:H]$ to get
\begin{align}
   &\frac{1}{2}\lVert\vec{Q}(H+1)\rVert^2-\frac{1}{2}\lVert \vec{Q}(1)\rVert^2 -V\sum_{t=1}^H\phi(\vec{A}(t))\nonumber\\&\leq nH-VH\phi^*+(BV+1)\sum_{t=1}^H[1-R(t)\mathbbm{1}\{\Omega_{c(t)}\}] +2(BV+1)\sum_{t=1}^H\sum_{i \in \mathcal{N}}f_i(\alpha_{c(t)} -d- 1)Y_i(t)R(t) \nonumber\\&\ \ \ \ + 3n\sum_{t=1}^H(t - \alpha_{c(t)} + d)+ \sum_{t=1}^H\sum_{i \in \mathcal{N}}W_i(t)Y_i(t)[\bar{S}_i - S_i(t)]
\end{align}
We then use $\vec{Q}(1) = \vec{0}$ and $\lVert \vec{Q}(H+1)\rVert \geq 0$, rearrange, and divide both sides by $VH$, use Jensen's inequality, and take expectations to obtain
\begin{align}\label{eqn:base_for_thm}
   &\phi^*-\mathbb{E}\left\{\phi\left(\frac{1}{H}\sum_{t=1}^H\vec{A}(t)\right)\right\}\nonumber\\&\leq \frac{n}{V}+\frac{(BV+1)}{VH}\sum_{t=1}^H\mathbb{E}\{[1-R(t)\mathbbm{1}\{\Omega_{c(t)}\}]\} +\frac{2(BV+1)}{VH}\sum_{t=1}^H\sum_{i \in \mathcal{N}}\mathbb{E}\{f_i(\alpha_{c(t)} -d- 1)Y_i(t)R(t)\} \nonumber\\&\ \ \ \ + \frac{3n}{VH}\sum_{t=1}^H\mathbb{E}\{(t - \alpha_{c(t)} + d)\} + \frac{1}{VH}\sum_{t=1}^H\sum_{i \in \mathcal{N}}\mathbb{E}\{W_i(t)Y_i(t)[\bar{S}_i - S_i(t)]\}
\end{align}
The following four lemmas bound the individual terms of the right hand side above, which gives Theorem~\ref{theorem:final_bound_2_}. We first bound the term $\sum_{t=1}^H\mathbb{E}\{[1-R(t)\mathbbm{1}\{\Omega_{c(t)}\}]\}$.
\begin{lemma}\label{lemma:1_r_t_omega}
   Assume $L \geq 2\kappa/\underline{\epsilon}$ with $\kappa >3$. We have that 
    \begin{align}
        \sum_{t=1}^H\mathbb{E}\{[1-R(t)\mathbbm{1}\{\Omega_{c(t)}\}]\} \leq  (2\gamma+d)\left[(n+1)+\frac{2n \zeta(\kappa-2)}{\pi_{\text{min}}(\kappa-2)}\right]
    \end{align}
     where $\zeta(x)$ for $x >1$ denotes the Riemann zeta function defined by $\zeta(x) = \sum_{j=1}^{\infty} j^{-x}$.
    \begin{proof}
   See Appendix~\ref{app:1_r_t_omega}.   
    \end{proof}
\end{lemma}
\begin{lemma}\label{lemma:UCB_cross_term}
We have that
\begin{align}
   \sum_{t=1}^H\sum_{i \in \mathcal{N}}\mathbb{E}\{f_i(\alpha_{c(t)} -d- 1)Y_i(t)R(t)\} \leq 2(2\gamma+d) \sqrt{nL\log(H)}\sqrt{\frac{H}{d}+1}
\end{align}
\begin{proof}
 See Appendix~\ref{app:UCB_cross_term}.
\end{proof}
\end{lemma}
\begin{lemma}\label{lemma:time_gap_sq}
    We have $\sum_{t=1}^H\mathbb{E}\{(t-\alpha_{c(t)}+d)\} \leq dH + \frac{1}{2}\lceil H/d\rceil[4\sigma^2+4\gamma d+2d^2]$.
    \begin{proof}
        See Appendix~\ref{app:time_gap_sq}.
    \end{proof}
\end{lemma}
We now focus on bounding the last term
$\sum_{t=1}^H\sum_{i \in \mathcal{N}}\mathbb{E}\{W_i(t)Y_i(t)[\bar{S}_i-S_i(t)]\}$.
Here, the $d$-slot delay in implementing scheduling decisions allows us
to control the dependence between the queue weights, scheduling
decisions, and subsequent service realizations. We begin with the
following preliminary lemma.
\begin{lemma}\label{lemma:mixing_lemma}
    Fix $i \in \mathcal{N}$. Consider an arbitrary initial distribution $\vec{q}$ over the states $\mathcal{S}_i$. For any $t \in \mathbb{N}$, we have $| \mathbb{E}\{S_i(t)| S_i(0) \sim \vec{q}\} - \bar{S}_i| \leq \frac{1}{\sqrt{\pi}_{\text{min}}}\exp\left( \frac{-\underline{\epsilon}t}{2}\right)$.
    \begin{proof}
        See Appendix~\ref{app:mixing_lemma}.
    \end{proof}
\end{lemma}

Now, we bound $ \sum_{t=1}^H\sum_{i \in \mathcal{N}}\mathbb{E}\{W_i(t)Y_i(t)[\bar{S}_i - S_i(t)]\}$.
\begin{lemma}\label{lemma:markov_cross_lemma}
   We have that
   \begin{align}
       \sum_{t=1}^H\sum_{i \in \mathcal{N}}\mathbb{E}\{W_i(t)Y_i(t)[\bar{S}_i - S_i(t)]\} \leq (BV+1)\left[\frac{H}{\sqrt{\pi}_{\text{min}}}\exp\left( \frac{-\underline{\epsilon}(d+1)}{2}\right)+ d\right]
   \end{align}
   \begin{proof}
        For $t \geq d+1$, we have
       \begin{align}
           &\mathbb{E}\{W_i(t)Y_i(t)[\bar{S}_i - S_i(t)]\} \nonumber\\& =_{(a)} \mathbb{E}\{W_i(t)Y_i(t)\mathbb{E}\{[\bar{S}_i - S_i(t)]|\mathcal{H}(t-d)\}\} \leq_{(b)} \frac{1}{\sqrt{\pi}_{\text{min}}}\exp\left( \frac{-\underline{\epsilon}(d+1)}{2}\right)\mathbb{E}\{W_i(t)Y_i(t)\} \nonumber\\& \leq_{(c)} \frac{(BV+1)}{\sqrt{\pi}_{\text{min}}}\exp\left( \frac{-\underline{\epsilon}(d+1)}{2}\right)\mathbb{E}\{Y_i(t)\}
       \end{align}
       where (a) follows from delayed measurability (Lemma~\ref{lemma:w_t_q_t}-4), (b) follows from Lemma~\ref{lemma:mixing_lemma}, and (c) follows from Lemma~\ref{lemma:det_queue_bnd}. Summing the above over $t \in [d+1:H]$, combining with $W_i(t)[\bar{S}_i - S_i(t)] \leq (BV+1)$ for $t \in [1:d]$ and $\sum_{i \in \mathcal{N}}Y_i(t) = 1$ for each $t \in [1:H]$, we have the result.      
\end{proof}
\end{lemma}

\paragraph{Proof of Theorem~\ref{theorem:final_bound_2_}} Using the results of Lemmas~\ref{lemma:1_r_t_omega},~\ref{lemma:UCB_cross_term},~\ref{lemma:time_gap_sq}, and~\ref{lemma:markov_cross_lemma} in \eqref{eqn:base_for_thm} we have that
\begin{align}\label{eqn:full}
    &\phi^*- \mathbb{E}\left\{\phi\left( \frac{1}{H}\sum_{t=1}^H\vec{A}(t)\right)\right\}\nonumber\\&\leq\frac{n}{V}  +\frac{n(BV+1)(2\gamma+d)}{VH}\left[n+1+ \frac{2n \zeta(\kappa-2)}{\pi_{\text{min}}(\kappa-2)}\right] +\frac{4(BV+1)(2\gamma+d)\sqrt{nL\log(H)}}{VH}\sqrt{\frac{H}{d}+1}\nonumber\\&\ \ \ \ +\frac{3n}{VH}\left[dH + \frac{1}{2}\lceil H/d\rceil(4\sigma^2+4\gamma d+2d^2)\right]+\frac{(BV+1)}{VH}\left[\frac{H}{\sqrt{\pi}_{\text{min}}}\exp\left( \frac{-\underline{\epsilon}(d+1)}{2}\right)+ d\right]
\end{align}
which establishes the theorem.
\section{Simulations}
\begin{figure*}[t]
    \centering

    \includegraphics[
        width=\linewidth,
        trim={0 0 0 0},
        clip
    ]{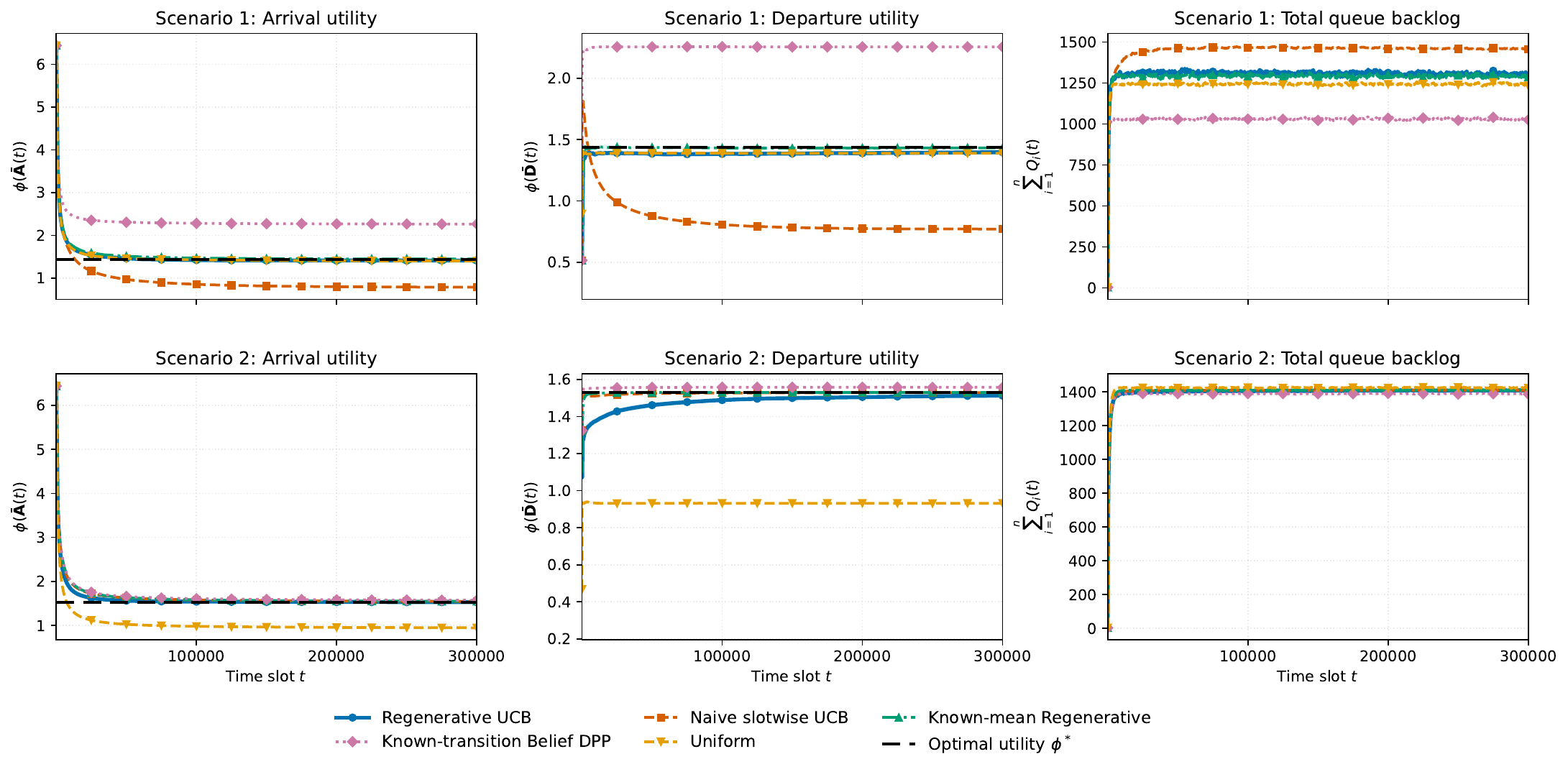}
    \caption{
        Performance comparison under the two simulation
    scenarios. The top and bottom rows correspond to Scenarios~1
    and~2, respectively. The columns show arrival utility,
    departure utility, and total queue backlog.
    }
    \label{fig:performance-comparison}
\end{figure*}

In this section, we evaluate the Algorithm through simulations and compare it against four baseline policies. Unless stated otherwise, all policies use~\eqref{eqn:intem_prob_} to compute the admission vector $\vec{A}(t)$. We consider the following policies:
\begin{enumerate}
    \item[(1)] \textbf{Regenerative UCB:}
    This is the proposed policy, given by our Algorithm.

    \item[(2)] \textbf{Known-Mean Regenerative:}
    This policy knows the true stationary service means $\{\bar{S}_i\}_{i\in\mathcal{N}}$ and uses the same regenerative-cycle structure as our Algorithm. Specifically, we replace \eqref{eqn:y_k_dis} of our Algorithm with $y_k \in \arg\max_{i\in\mathcal{N}}
        \bar{S}_i Q_i(\alpha_k-d)$. This policy isolates the performance loss associated with learning the stationary service means.

    \item[(3)] \textbf{Naive Slotwise UCB:}
    This policy does not know the stationary service means and ignores temporal dependence in the service observations. It updates its UCB estimates using all observations obtained when a queue is selected and chooses $y(t)\in\arg\max_{i\in\mathcal{N}}
        \operatorname{UCB}_i(t-1)Q_i(t)$.
     \item[(4)] \textbf{Known-Transition Belief DPP:}
This policy knows the transition matrix $\mathbf{P}^i$ of each channel $i$, but receives the same bandit feedback as our algorithm: it observes the state of a channel only when that channel is activated. For each $i\in\mathcal{N}$, let $\tau_i(t)<t$ denote the most recent time slot before $t$ in which channel $i$ was activated, and let $s_i(\tau_i(t))\in[m_i]$ denote the index of the state observed during that slot. The policy maintains the information  $\left\{\bigl(\tau_i(t),s_i(\tau_i(t))\bigr):i\in\mathcal{N}\right\}$. The belief vector $\mathbf{b}^i(t)\in\mathbb{R}^{m_i}$ for channel $i$ at the beginning of time slot $t$ is
\begin{align}
\mathbf{b}^i(t)
=\begin{cases}
    \left((\mathbf{P}^i)^\top\right)^{t-\tau_i(t)}
\mathbf{e}_{s_i(\tau_i(t))} & \text{ if queue $i$ has been assigned previously}\\
\vec{\pi}^i & \text{ otherwise}
\end{cases}
\end{align}
where $\mathbf{e}_k$ denotes the $k$-th standard basis vector in $\mathbb{R}^{m_i}$. Thus, $b_j^i(t)$ is the conditional probability that channel $i$ is in state $j$ at time $t$, given the available observations.

Let $s_j^i$ denote the service offered by channel $i$ in state $j$. The conditional expected service from activating channel $i$ is $\widehat{r}^i(t)
=
\sum_{j\in[m_i]} s_j^i b_j^i(t)$. The channel is then selected according to the queue-weighted belief-based max-weight rule $y(t)
\in
\arg\max_{i\in\mathcal{N}}
Q_i(t)\widehat{r}_i(t)$.
After channel $y(t)$ is activated, its current state is observed and its corresponding observation time and state are updated. 

    \item[(5)] \textbf{Uniform Random:}
    In every time slot, this policy selects a queue uniformly at random from $\mathcal{N}$.
\end{enumerate}
We consider two simulation scenarios. Plots of the two Scenarios are given in Figure~\ref{fig:performance-comparison}, where the top row corresponds to Scenario 1 and the bottom row corresponds to Scenario 2. Both these cases consider the case $n = 4$, with the proportional fair utility function $\phi(\vec{A}) = \sum_{i=1}^n \log(1 + 4A_i)$ with the two-state service space $\mathcal{S}_i=\{0.05,1\}$
for each queue $i \in \mathcal{N}$. Scenario~1 represents a setting in which the optimal stationary state-oblivious benchmark randomizes across all queues, whereas in Scenario~2, it always activates queue~1. See Appendix~\ref{app:scenario_des} for the complete set of parameters used in each Scenario.

In both figures, each simulated curve shows the average over 30 independent runs, and the shaded region shows the corresponding pointwise 95\% confidence interval. Where a shaded region is not discernible, it is too narrow to distinguish from the curve. For Regenerative UCB, we set $L=2\kappa/\epsilon_{\min}$ with $\kappa=0.025$, which gives good finite-horizon performance in both scenarios despite being below the sufficient theoretical threshold of $3$. Figure~\ref{fig:L-sensitivity} in Appendix~\ref{app:sensitivity} shows how departure utility and queue backlog vary with $\kappa$.

For both Scenarios in Figure~\ref{fig:performance-comparison} the left panel plots the utility of the cumulative time-average admission vector $\phi\bigl(\vec{\bar{A}}(t)\bigr)$, where $\vec{\bar{A}}(t)
=
\frac{1}{t}\sum_{\tau=1}^{t}\vec{A}(\tau)$
for each policy. The middle panel plots the utility of the cumulative time-average departure vector $\phi\bigl(\vec{\bar{D}}(t)\bigr)$, where
 $\vec{\bar{D}}(t)
=
\frac{1}{t}\sum_{\tau=1}^{t}\vec{D}(\tau)$. The dashed horizontal lines in the utility panels represent $\phi^*$, the optimal utility achievable by a stationary state-oblivious admission and activation policy. The right panel plots the total queue backlog $\sum_{i\in\mathcal{N}}Q_i(t)$ and illustrates the congestion associated with each policy.

In the arrival utility curve, all the policies temporarily achieve an arrival utility above $\phi^*$ by admitting data faster than they can be served and accumulating backlog in their queues. Baseline~(2), the known-mean regenerative policy, is expected to outperform Regenerative UCB because it replaces the learned UCB estimates with the true stationary service means $\bar{S}_i$ while retaining the same regenerative scheduling structure. This behavior is generally observed in both scenarios and isolates the performance loss caused by learning the unknown stationary means.

The naive slotwise-UCB policy in Baseline~(3) does not account for the Markovian dependence of the service observations and performs poorly, particularly in Scenario~1. Its time-average departure utility eventually falls substantially below $\phi^*$, while its queue backlog remains large. Interestingly, in Scenario~1, its departure utility initially exceeds $\phi^*$. This is not contradictory: $\phi^*$ is the optimal state-oblivious benchmark, not an upper bound on finite-horizon utility under Markovian service. Although the uniform-random policy in Baseline~(5) performs reasonably well in Scenario~1, it performs poorly in Scenario~2. In the latter scenario, the optimal stationary state-oblivious policy assigns all activations to the strongest channel, making uniform activation highly inefficient. Hence, the two scenarios are complementary since each naive baseline fails in one of them.

Baseline~(4), the known-transition belief-DPP policy, achieves the strongest departure-utility performance. In Scenario~1, its departure utility appears to approach a value substantially above $\phi^*$. This does not contradict the optimality of $\phi^*$ because $\phi^*$ is optimal only over stationary state-oblivious policies. In contrast, the belief-DPP policy uses the known transition matrices, the most recently observed channel states, and the elapsed times since those observations to make history-dependent scheduling decisions. The results therefore demonstrate that temporal correlation can potentially be exploited to achieve utility beyond the stationary state-oblivious benchmarks. However, recall that the known-transition belief-DPP policy requires the knowledge of the transition probability matrices of the Markov chains. Extending this approach to the setting in which the Markovian dynamics are unknown, while simultaneously performing utility optimization, is considerably more challenging and represents an interesting direction for future work.

\begin{figure*}[t]
    \centering
    \includegraphics[width=\linewidth]
        {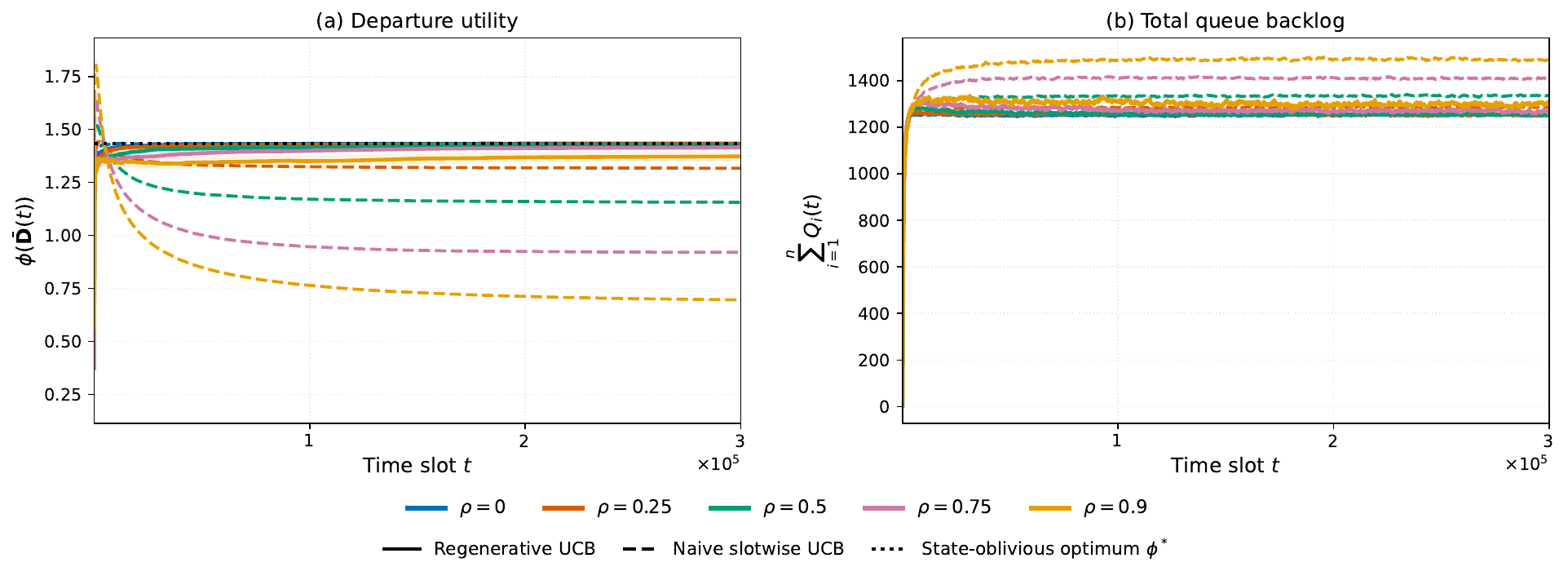}
    \caption{
        Effect of temporal dependence on departure utility (left)
        and total queue backlog (right), with stationary service
        distributions held fixed. Colors indicate $\rho$, while
        solid and dashed curves correspond to Regenerative UCB
        and naive slotwise UCB, respectively. Curves show averages
        over $30$ independent simulation runs, and shaded regions
        indicate pointwise $95\%$ confidence intervals.
        The dotted horizontal line in the left panel marks the
        common optimal stationary state-oblivious utility $\phi^*$.
    }
    \label{fig:rho_comparison}
\end{figure*}

Figure~\ref{fig:rho_comparison} examines the effect of temporal
dependence in a system with $n=4$ queues. We retain the service-state
values and stationary distributions from Scenario~1 and vary the
transition matrices according to  $\vec{P}^{\,i}(\rho)
    = \rho\vec{I} + (1-\rho)\vec{1}\vec{\pi}^{\,i} \text{ for }\rho\in[0,1)$, 
where $\vec{I}$ is the $2\times2$ identity matrix, $\vec{1}$ is the
two-dimensional column vector of ones, and $\vec{\pi}^{\,i}$ is the
stationary distribution of queue~$i$ in Scenario~1, written as a row
vector. This construction preserves $\vec{\pi}^{\,i}$ for every
$\rho$. Consequently, the stationary mean service rates $\bar{S}_i$
and the optimal stationary state-oblivious utility $\phi^*$ remain
unchanged throughout the experiment. The corresponding spectral
gap satisfies $\epsilon_{\min}=1-\rho^2$. Each service process is
i.i.d.\ when $\rho=0$, while larger values of $\rho$ produce stronger
temporal dependence.

For each value of $\rho$, we compare the departure utility and total
queue backlog of Regenerative UCB and naive slotwise UCB. We hold
$\kappa$ and the other tuning coefficients fixed and recompute $L$
and $d$ using the corresponding spectral gap. Both policies use the same confidence parameter \(L\) in their UCB indices. The parameter settings are provided in
Appendix~\ref{app:scenario_des}. Both algorithms perform well for
small $\rho$. Over the tested range, increasing temporal dependence
degrades the departure utility of naive slotwise UCB, whereas
Regenerative UCB remains close to the benchmark with comparable
or smaller queue backlogs.

\section{Discussion and Open Questions}\label{sec:discussion}

Our guarantees are relative to the optimal stationary state-oblivious policy, which need not be globally optimal under Markovian dynamics. A policy with known transitions can exploit the last observed channel states and the time since each observation. Baseline~(4) demonstrates that this information can yield utility substantially above our benchmark. Developing an unknown-transition counterpart requires learning dynamics from partial, adaptively collected observations, maintaining beliefs that account for estimation uncertainty, and integrating belief-based scheduling with admission control and queue stability. Establishing guarantees relative to an optimal transition-aware policy is an important direction for future work, requiring both learning the transition structure and controlling the resulting partially observed queueing system.

\section{Conclusions}
We studied network utility maximization under restless Markovian bandit feedback and developed a UCB-based algorithm combining regenerative-cycle sampling with Lyapunov drift-plus-penalty optimization. Over a horizon of $H$ slots, the algorithm achieves an $\mathcal{O}(\log(H)/\sqrt{H})$ utility gap, relative to the optimal stationary state-oblivious stabilizing policy, while providing  $\mathcal{O}(\sqrt{H})$ deterministic queue-length bounds that imply rate stability. Important directions for future work include obtaining guarantees relative to transition-aware belief-based benchmarks when the Markov dynamics are unknown and extending the framework to general interference constraints, which would require coordinating regenerative sampling across simultaneously scheduled channels.

\bibliographystyle{IEEEtran} 
\bibliography{main.bib}
\newpage
\appendix
\section{Pseudocode of the Algorithm}\label{app:algorithm}
\begin{algorithm}[H]
\label{algo:81}
\tcc{The subroutines DECISIONS and UPDATE are given in Algorithms~\ref{algo:shed_subroute} and ~\ref{algo:subroute}, respectively }
Initialize $Q_i(1) = 0$, $t = 0$ (Keeps track of the current time slot), $\hat{S}_i(0) = 0 $, and $N_i(0) = 0$ for each $i \in \mathcal{N}$.\\ 
\tcc{System Initialization.  }
\For{each $k \in \{1,2,\dots,n\}$}{
    Set $t \gets t+1$ and $S_k(t), \vec{Q}(t+1) \leftarrow \text{DECISIONS}(t, k, \vec{Q}(t))$.\\
    $\hat{\vec{S}}(t),\vec{N}(t),\textbf{UCB}(t) \leftarrow$ UPDATE($t, 1, k, S_k(t),\hat{\vec{S}}(t-1),\vec{N}(t-1)$)\\
    Set $s^k = S_k(t)$\\
    Set $t \gets t+1$ and $S_k(t), \vec{Q}(t+1) \leftarrow \text{DECISIONS}(t, k, \vec{Q}(t))$.\\
    \textbf{While  $S_k(t) \neq s^k$}\\
\hspace*{1em}  $\hat{\vec{S}}(t),\vec{N}(t),\textbf{UCB}(t) \leftarrow$ UPDATE($t, 1, k, S_k(t),\hat{\vec{S}}(t-1),\vec{N}(t-1)$)\\
\hspace{1em} Set $t \gets t+1$ and $S_k(t), \vec{Q}(t+1) \leftarrow \text{DECISIONS}(t, k, \vec{Q}(t))$.\\
 $\hat{\vec{S}}(t),\vec{N}(t),\textbf{UCB}(t) \leftarrow$ UPDATE($t, 0, k, S_k(t),\hat{\vec{S}}(t-1),\vec{N}(t-1)$)\\
\If{$k=n$}{
    Select and store $y_{n+1}
    \in
    \arg\max_{i\in\mathcal N}
    \operatorname{UCB}_i(t)Q_i(t+1)$
}
\For{each $\tau \in \{1,2,\dots,d\}$}{
Set $t \gets t+1$ and $S_k(t), \vec{Q}(t+1) \leftarrow \text{DECISIONS}(t, k, \vec{Q}(t))$.\\
 $\hat{\vec{S}}(t),\vec{N}(t),\textbf{UCB}(t) \leftarrow$ UPDATE($t, 0, k, S_k(t),\hat{\vec{S}}(t-1),\vec{N}(t-1)$)\\
}

}
\tcc{Main Operation.  }
\For{each cycle $k \in \{n+1,n+2,\dots\}$}{
Set $t \gets t+1$ and $S_{y_k}(t), \vec{Q}(t+1) \leftarrow \text{DECISIONS}(t, y_k, \vec{Q}(t))$.\\
\textbf{While  $S_{y_k}(t) \neq s^{y_k}$}\\
\hspace*{1em} $\hat{\vec{S}}(t),\vec{N}(t),\textbf{UCB}(t) \leftarrow$ UPDATE($t, 0, y_k, S_{y_k}(t),\hat{\vec{S}}(t-1),\vec{N}(t-1)$)\\
\hspace{1em} Set $t \gets t+1$ and $S_{y_k}(t), \vec{Q}(t+1) \leftarrow \text{DECISIONS}(t, y_k, \vec{Q}(t))$.\\
$\hat{\vec{S}}(t),\vec{N}(t),\textbf{UCB}(t) \leftarrow$ UPDATE($t, 1, y_k, S_{y_k}(t),\hat{\vec{S}}(t-1),\vec{N}(t-1)$)\\

Set $t \gets t+1$ and $S_{y_k}(t), \vec{Q}(t+1) \leftarrow \text{DECISIONS}(t, y_k, \vec{Q}(t))$.\\
\textbf{While  $S_{y_k}(t) \neq s^{y_k}$}\\
\hspace*{1em} $\hat{\vec{S}}(t),\vec{N}(t),\textbf{UCB}(t) \leftarrow$ UPDATE($t, 1, y_k, S_{y_k}(t),\hat{\vec{S}}(t-1),\vec{N}(t-1)$)\\
\hspace{1em} Set $t \gets t+1$ and $S_{y_k}(t), \vec{Q}(t+1) \leftarrow \text{DECISIONS}(t, y_k, \vec{Q}(t))$.\\

$\hat{\vec{S}}(t),\vec{N}(t),\textbf{UCB}(t) \leftarrow$ UPDATE($t, 0, y_k, S_{y_k}(t),\hat{\vec{S}}(t-1),\vec{N}(t-1)$)\\
Select and store $y_{k+1}
    \in
    \arg\max_{i\in\mathcal N}
    \operatorname{UCB}_i(t)Q_i(t+1)$\\
\For{each $\tau \in \{1,2,\dots,d\}$}{
Set $t \gets t+1$ and $S_{y_k}(t), \vec{Q}(t+1) \leftarrow \text{DECISIONS}(t, y_k, \vec{Q}(t))$.\\
$\hat{\vec{S}}(t),\vec{N}(t),\textbf{UCB}(t) \leftarrow$ UPDATE($t, 0, y_k, S_{y_k}(t),\hat{\vec{S}}(t-1),\vec{N}(t-1)$)\\
}
}

\caption{UCB based algorithm }
\end{algorithm}

\begin{algorithm}[H]
 Find $\vec{A}(t)$ by solving
  \begin{align}\label{eqn:intem_prob__}
      &\vec{A}(t) = \arg\min_{\vec{A} \in [0,1]^n}-V\phi(\vec{A})+\sum_{i  \in \mathcal{N}}  A_iQ_i(t).
  \end{align}
  and admit $A_i(t)$ units of data to each queue $i\in\mathcal N$.\\
Schedule queue $k$ for service and observe $S_k(t)$.\\
\For{each $i \in \mathcal{N}$}{
Update queue $i$
\begin{align}
    Q_i(t+1) = \max\{Q_i(t) + A_i(t) - \mathbbm{1}\{k = i\}S_i(t),0\} 
\end{align}
}
Return $S_k(t),\vec{Q}(t+1)$.
\caption{DECISIONS Subroutine($t, k, \vec{Q}(t)$) }\label{algo:shed_subroute}
\end{algorithm}
\begin{algorithm}[H]
\tcc{The variable Ph is a binary variable used to indicate whether $t$ belongs to phase 2 of a cycle or not, $\text{Ph} = 1$ means $t$ belongs to phase 2 of some cycle.  }
\For{each $i \in \mathcal{N}$}{
Set
\begin{align}
    \hat{S}_i(t) = \begin{cases}
        \hat{S}_i(t-1) & \text{ if } i \neq k \text{ or Ph} = 0 \\
        \frac{\hat{S}_i(t-1)N_i(t-1)+S_i(t)}{N_i(t-1)+1} & \text{ if } i = k \text{ and Ph} = 1
    \end{cases}
\end{align}\\
Set $N_i(t) = N_i(t-1) + \mathbbm{1}\{i = k, \text{Ph } = 1 \}$.\\
Set
\begin{align}
    \text{UCB}_i(t)  =\begin{cases}
    \min\left\{1,  \hat{S}_i(t) + \sqrt{\frac{L\log(N(t))}{N_i(t)}}\right\} & \text{ if } N_i(t) >0\\
    1& \text{ otherwise}
    \end{cases}   
\end{align}
(Recall $N(t) = \sum_{i \in \mathcal{N}}N_i(t)$).\\
}
Return $\hat{\vec{S}}(t),\vec{N}(t),\textbf{UCB}(t)$, where $\vec{N}(t) = [N_1(t),\dots, N_n(t)]$ (this is not the same as the scalar $N(t) = \sum_{i \in \mathcal{N}}N_i(t)$).
\caption{UPDATE Subroutine($t, \text{Ph},k,S_k(t), \hat{\vec{S}}(t-1),\vec{N}(t-1)$)}\label{algo:subroute}
\end{algorithm}
\section{Simulation Scenario Descriptions}\label{app:scenario_des}
Unless otherwise stated, the simulations in Figure~\ref{fig:performance-comparison} and Figure~\ref{fig:rho_comparison} use a horizon of $H=300{,}000$ slots and the parameters
\begin{align}\label{eqn:V_Set}
&V=0.2H^{1/2}\approx 109.54\nonumber\\&
d=\min(H,\left\lceil 2\log(H)/\epsilon_{\text{min}}\right\rceil) \text{ (equal to 322 in Scenario 1 and 40 in Scenario 2 in Figure~\ref{fig:performance-comparison})}
\nonumber\\&
L= 2\kappa/\epsilon_{\text{min}} \text{ with } \kappa = 0.025.
\end{align}
All queues are initialized with $Q_i(1)=0$. At the beginning of each independent simulation run, the channel states are sampled independently from their stationary distributions. The entire restless channel trajectory is generated before the policies are evaluated, and all policies use the same trajectory within each run. Thus, the policy comparisons use common random numbers. Ties in the maximization-based scheduling rules are broken
deterministically by selecting the queue with the smallest index
among the maximizers. The reported curves are averaged over $30$ independent simulation runs.

For Figure~\ref{fig:performance-comparison}, Scenario~1 uses the transition matrices
\begin{align}
P_1 &=
\begin{bmatrix}
0.970 & 0.030\\
0.080 & 0.920
\end{bmatrix},
&
P_2 &=
\begin{bmatrix}
0.940 & 0.060\\
0.050 & 0.950
\end{bmatrix},\\
P_3 &=
\begin{bmatrix}
0.985 & 0.015\\
0.025 & 0.975
\end{bmatrix},
&
P_4 &=
\begin{bmatrix}
0.900 & 0.100\\
0.180 & 0.820
\end{bmatrix}.
\end{align}

For Scenario~2, the transition matrices are
\begin{align}
P_1 &=
\begin{bmatrix}
0.640 & 0.360\\
0.040 & 0.960
\end{bmatrix},
&
P_2 &=
\begin{bmatrix}
0.980 & 0.020\\
0.380 & 0.620
\end{bmatrix},\\
P_3 &=
\begin{bmatrix}
0.968 & 0.032\\
0.368 & 0.632
\end{bmatrix},
&
P_4 &=
\begin{bmatrix}
0.988 & 0.012\\
0.388 & 0.612
\end{bmatrix}.
\end{align}
For both scenarios, the rows and columns of each transition matrix are ordered according to the service states $(0.05,1)$. Under this ordering, the stationary distributions used to initialize the channels are
\begin{align}
\text{Scenario~1:}\qquad
&\boldsymbol{\pi}^1=[8/11,3/11],&
&\boldsymbol{\pi}^2=[5/11,6/11],\nonumber\
&\boldsymbol{\pi}^3=[5/8,3/8],&
&\boldsymbol{\pi}^4=[9/14,5/14],
\end{align}
and
\begin{align}
\text{Scenario~2:}\qquad
&\boldsymbol{\pi}^1=[0.10,0.90],&
&\boldsymbol{\pi}^2=[0.95,0.05],\nonumber\
&\boldsymbol{\pi}^3=[0.92,0.08],&
&\boldsymbol{\pi}^4=[0.97,0.03].
\end{align}
Figure~\ref{fig:rho_comparison} uses the Scenario~1 stationary distributions above in the computation of the transition probability matrices $\vec{P}^i(\rho)$.

For the naive slotwise-UCB baseline, queues $1,\ldots,n$ are scheduled sequentially during the first $n$ slots, thereby providing one initial service observation from each queue. Beginning in slot $n+1$, the policy computes its UCB indices using all service observations previously collected when each queue was scheduled.

For the known-transition belief-DPP baseline, the initial belief for channel $i$ is its stationary distribution, so that $\boldsymbol{b}_i(1)=\boldsymbol{\pi}^i$. If channel $i$ is not scheduled in slot $t$, its belief is propagated according to
\begin{align}
\boldsymbol{b}_i(t+1)=P_i^{\mathsf T}\boldsymbol{b}_i(t).
\end{align}
If channel $i$ is scheduled and state $j$ is observed, its one-step predictive belief is updated according to
\begin{align}
\boldsymbol{b}_i(t+1)=P_i^{\mathsf T}\boldsymbol{e}_j,
\end{align}
where $\boldsymbol{e}_j$ is the $j$-th standard basis vector.

For Scenario~1, the optimal activation probabilities are
\begin{align}
\vec{p}^{*}
&=
(0.0678,0.4366,0.2612,0.2344),
\end{align}
and the corresponding optimal admission vector is
\begin{align}
\vec{A}^{*}
&=
(0.0209,0.2481,0.1061,0.0912).
\end{align}
The optimal utility is
\begin{align}
\phi^*
=
\phi(\vec{A}^{*})
\approx 1.4347.
\end{align}

For Scenario~2, the optimal activation probabilities are
\begin{align}
\vec{p}^{*}
&=
(1,0,0,0),
\end{align}
and the corresponding optimal admission vector is
\begin{align}
\vec{A}^{*}
&=
(0.905,0,0,0).
\end{align}
The optimal utility is
\begin{align}
\phi^*
=
\phi(\vec{A}^{*})
=
\log(1+4(0.905))
\approx 1.5304.
\end{align}


\section{Sensitivity Simulations}\label{app:sensitivity}
\begin{figure*}[t]
    \centering

    \includegraphics[
        width=\linewidth,
        trim={0 0 0 0},
        clip
    ]{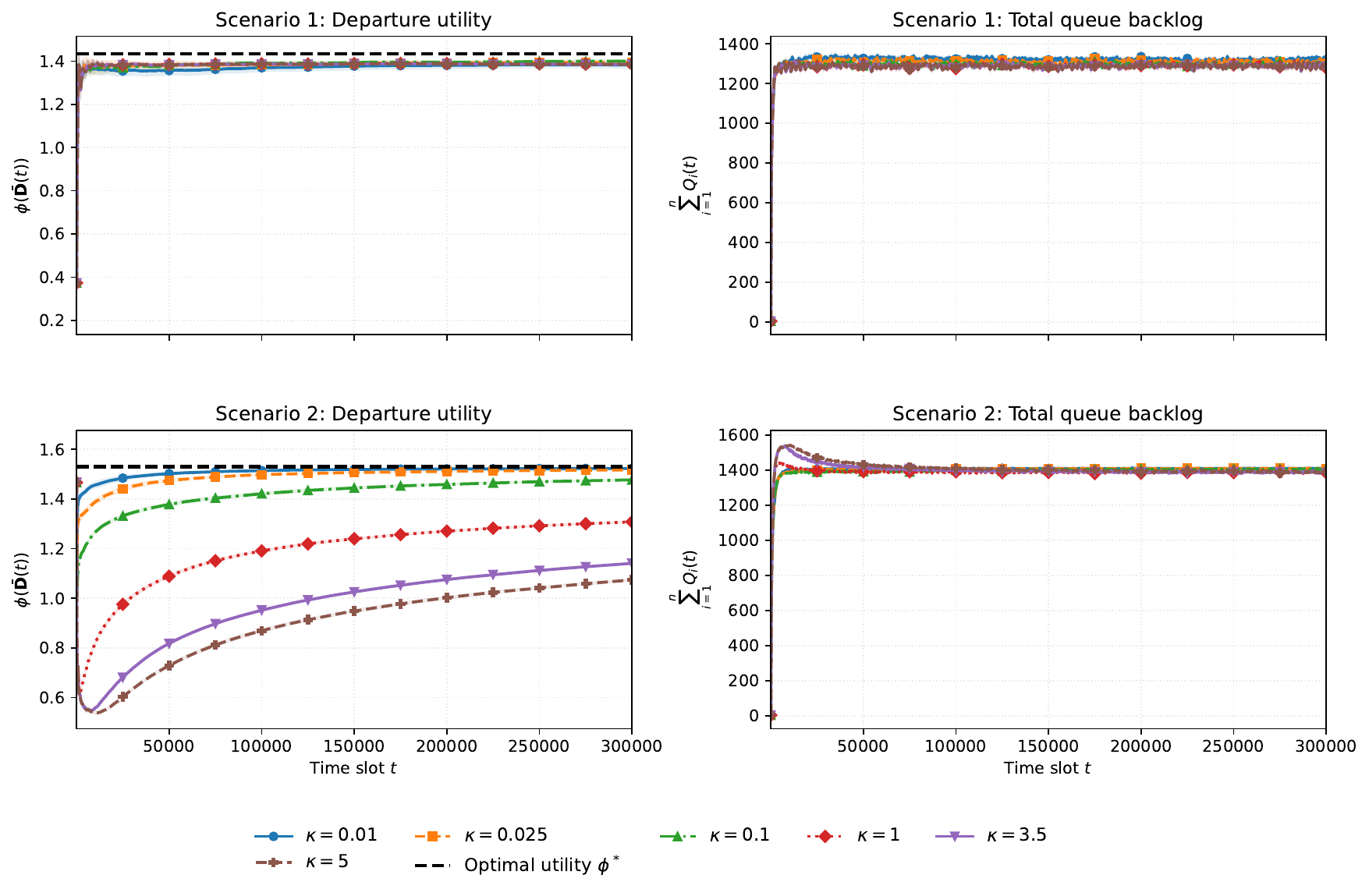}
    \caption{
        Sensitivity of Regenerative UCB  to $\kappa$, where the confidence parameter $L$ is chosen as $L = 2\kappa/\epsilon_{\text{min}}$.
        The top and bottom rows correspond to Scenarios~1 and~2,
        respectively. In each row, the left panel shows the departure
        utility and the right panel shows the total queue backlog.
        Curves and shaded regions represent averages and $95\%$
        confidence intervals, respectively, over the independent
        simulation runs.
    }
    \label{fig:L-sensitivity}
\end{figure*}

Figure~\ref{fig:L-sensitivity} shows the sensitivity of Regenerative UCB to $\kappa$, with $L=2\kappa/\epsilon_{\text{min}}$. The top row corresponds to Scenario~1 and the bottom row to Scenario~2. In each row, the left panel shows the utility of the cumulative time-average departure vector, and the right panel shows the total queue backlog. Each curve is averaged over $30$ independent simulation runs, with shading indicating the pointwise $95\%$ confidence interval. Where the shading is not visible, the interval is too narrow to distinguish from the curve. The dashed horizontal lines in the departure utility plots mark the optimal stationary state-oblivious utility $\phi^{*}$. Within each scenario, all other algorithm parameters are held fixed across values of $\kappa$.

Theorem~\ref{theorem:final_bound_2_} requires $\kappa>3$ as a sufficient condition for the concentration bounds used in the analysis. This condition may be conservative for finite-horizon tuning. In Scenario~2, the departure-utility curves for $\kappa\in\{0.01,0.025\}$ come closest to $\phi^*$ over the plotted horizon, while their total queue backlogs are comparable to those for the other tested values. For $\kappa\in\{1,3.5,5\}$, the departure-utility curves are still rising at $H=300{,}000$.

\section{Proof of Corollary~\ref{corr:dep_util}}\label{app:dep_utility}
By the definition of $\vec{D}(t)$, the queue dynamics can be written as $\vec{Q}(t+1)
=
\vec{Q}(t)+\text{A}(t)
-\vec{D}(t)
$. Summing over $t\in\{1,\ldots,H\}$ and using $\vec{Q}(1)=\vec{0}$ gives $\frac{1}{H}\sum_{t=1}^{H}
\vec{D}(t)
=
\frac{1}{H}\sum_{t=1}^{H}
\vec{A}(t)
-
\frac{\vec{Q}(H+1)}{H}$.

By the Lipschitz property of $\phi$ in Assumption~\textbf{A1},
\begin{align}
\phi\left(
\frac{1}{H}\sum_{t=1}^{H}
\vec{D}(t)
\right)
&\geq
\phi\left(
\frac{1}{H}\sum_{t=1}^{H}
\vec{A}(t)
\right) - \frac{\sqrt{n}B}{H}
\left\lVert
\vec{Q}(H+1)
\right\rVert\geq
\phi\left(
\frac{1}{H}\sum_{t=1}^{H}
\vec{A}(t)
\right)-\frac{nB(BV+1)}{H},
\end{align}
where the second inequality follows from~\eqref{eqn:BV+1}.
Setting $V=\sqrt{H}$, taking expectations, and applying the arrival-utility guarantee \eqref{eqn:specific} completes the proof.
\section{Proof of Lemma~\ref{lemma:det_queue_bnd}}\label{app:det_queue_bnd}

We use induction. The result is trivially true for $t = 1 $. Assume for some $t\geq 1$, $Q_i(t) \leq BV+1$. We prove that $Q_i(t+1) \leq  BV+1$.

\noindent
\textbf{Case 1:} $Q_i(t) \leq BV$: The queueing equation~\eqref{eqn:queue_eqn_2} shows $Q_i(t)$ increases by at most one every time slot so $Q_i(t+1) \leq Q_i(t) +1$.

\noindent
\textbf{Case 2:} $Q_i(t) > BV$. We prove that $A_i(t) = 0$, which establishes the result. Assume the contrary.  Define $\vec{\tilde{A}}(t) \in [0,1]^n$ such that
\begin{align}
    \tilde{A}_k(t) = \begin{cases}
    0 & \text{ if } k = i\\
     A_k(t) & \text{otherwise}
    \end{cases}
\end{align}
From the subgradient inequality for the convex function $f(\vec{A}) = -V\phi(\vec{A})+\sum_{i \in \mathcal{N}}A_iQ_i(t)$, we have
\begin{align}
   \sum_{k \in \mathcal{N}}g_k(A_k(t)-\tilde{A}_k(t)) \leq f(\vec{A}(t)) - f(\vec{\tilde{A}}(t)) \leq 0 
\end{align}
where $\vec{g}$ is a subgradient of $f$ at $\tilde{\vec{A}}(t)$, and the last inequality follows from the optimality of $\vec{A}(t)$ in the intermediate problem. Now, notice that by the definition of $\vec{\tilde{A}}(t)$, we have
\begin{align}
     &\sum_{k \in \mathcal{N}}g_k(A_k(t)-\tilde{A}_k(t))=  g_{i}A_{i}(t) = A_{i}(t)\left[-V\frac{\partial\phi(\tilde{\vec{A}}(t))}{\partial \tilde{A}_{i}(t)}+ Q_i(t)\right] > A_{i}(t)\left[-VB + VB\right] = 0\nonumber
\end{align}
This is a contradiction and we are done.

\section{Proof of Lemma~\ref{lemma:Omega_event_lemma}}\label{app:Omega_event_lemma}
We begin with the following Lemma.
\begin{lemma}\label{lemma:Markov_Hoeffding}
Consider a finite-state, irreducible Markov chain
$\{X_t:t\geq 1\}$ with state space
$\mathcal{S}=\{x^1,\ldots,x^m\}$, transition matrix
$\vec P$, initial distribution $\vec q$, and stationary
distribution $\vec\pi$. For $f:\mathcal{S}\to\mathbb{R}$,
write
\[
\vec\pi(f)=\sum_{j=1}^m\pi_j f(x^j),
\qquad
N_q=\max_{j\in[m]}\frac{q_j}{\pi_j}.
\]
Let $\widetilde{\vec P}$ be the time reversal of $\vec P$,
given by
\[
\widetilde P_{k,l}=\frac{\pi_lP_{l,k}}{\pi_k},
\]
and let $\widehat{\vec P}=\widetilde{\vec P}\vec P$.
Suppose $\widehat{\vec P}$ is irreducible, as guaranteed
by Assumption~\textbf{A5} for the chains in our model.
Define
\[
\epsilon_P=1-\lambda_2(\widehat{\vec P}),
\]
where $\lambda_2(\widehat{\vec P})$ is the second-largest
eigenvalue of $\widehat{\vec P}$.

Then, for any $f:\mathcal{S}\to[0,1]$, integer $M\geq1$,
and $\eta>0$,
\begin{align}
\mathbb P_{\vec q}\left\{
    \frac{1}{M}\sum_{t=1}^M f(X_t)-\vec\pi(f)
    >\eta
\right\}
&\leq N_q\exp\left(-\frac{M\eta^2\epsilon_P}{2}\right),
\label{eq:markov_hoeffding_upper}\\
\mathbb P_{\vec q}\left\{
    \frac{1}{M}\sum_{t=1}^M f(X_t)-\vec\pi(f)
    <-\eta
\right\}
&\leq N_q\exp\left(-\frac{M\eta^2\epsilon_P}{2}\right).
\label{eq:markov_hoeffding_lower}
\end{align}
\end{lemma}

\begin{proof}
We prove the upper-tail bound. The lower-tail bound
follows by applying the same argument to $1-f$.

For $\vec x,\vec y\in\mathbb R^m$, define
\[
\langle\vec x,\vec y\rangle_{\vec\pi}
    =\sum_{j=1}^m\pi_jx_jy_j,
\qquad
\|\vec x\|_{2,\vec\pi}
    =\sqrt{\langle\vec x,\vec x\rangle_{\vec\pi}},
\qquad
\vec\pi(\vec x)=\sum_{j=1}^m\pi_jx_j.
\]
Let $\gamma$ be the operator norm of $\vec P$ on
the mean-zero subspace:
\[
\gamma
=\sup_{\substack{\|\vec x\|_{2,\vec\pi}=1\\
                 \vec\pi(\vec x)=0}}
  \|\vec P\vec x\|_{2,\vec\pi}.
\]
Since $\widetilde{\vec P}$ is the adjoint of $\vec P$
with respect to $\langle\cdot,\cdot\rangle_{\vec\pi}$,
\begin{align}
\gamma^2
&=\sup_{\substack{\|\vec x\|_{2,\vec\pi}=1\\
                  \vec\pi(\vec x)=0}}
  \langle\vec x,\widehat{\vec P}\vec x\rangle_{\vec\pi}
 =\lambda_2(\widehat{\vec P})
 =1-\epsilon_P.
\label{eq:gamma_epsilon_relation}
\end{align}
The second equality follows from the Rayleigh--Ritz
characterization: $\widehat{\vec P}=\vec P^{\,*}\vec P$
is self-adjoint and positive semidefinite, while its
eigenvalue $1$ is simple with eigenspace spanned by
the constant vector. Thus $\gamma<1$.

By Theorem~1 of \cite{FanJiangSun2021}, when the chain
starts from stationarity,
\[
\mathbb P_{\vec\pi}\left\{
    \frac{1}{M}\sum_{t=1}^M f(X_t)-\vec\pi(f)
    >\eta
\right\}
\leq
\exp\left(
    -2M\eta^2\frac{1-\gamma}{1+\gamma}
\right).
\]
Moreover, by
\eqref{eq:gamma_epsilon_relation},
\[
\frac{1-\gamma}{1+\gamma}
=\frac{\epsilon_P}{(1+\gamma)^2}
\geq\frac{\epsilon_P}{4}.
\]

For any event $\mathcal E$ determined by the chain's
trajectory, conditioning on $X_1$ gives
\begin{align}
\mathbb P_{\vec q}(\mathcal E)
&=\sum_{j=1}^m q_j\mathbb P_{x^j}(\mathcal E)\\
&=\sum_{j=1}^m
  \frac{q_j}{\pi_j}\pi_j
  \mathbb P_{x^j}(\mathcal E)\\
&\leq N_q\mathbb P_{\vec\pi}(\mathcal E).
\end{align}
Applying this comparison to the upper-tail event yields
\[
\mathbb P_{\vec q}\left\{
    \frac{1}{M}\sum_{t=1}^M f(X_t)-\vec\pi(f)
    >\eta
\right\}
\leq
N_q\exp\left(-\frac{M\eta^2\epsilon_P}{2}\right).
\]
Applying the upper-tail bound to $1-f$ gives the
lower-tail bound.
\end{proof}
Now, we use the above lemma to prove the following lemma.
\begin{lemma}\label{lemma:hoeffding_like_lemma}
Fix $i \in \mathcal{N}$. Assume $L$ is such that $L \geq \frac{2 \kappa}{\underline{\epsilon}}$, where $\kappa >1$. For $t,w  \in \mathbb{N}$ such that $w\leq t$, define 
\begin{align}\label{eqn:c_t_w}
c_{t,w} = \sqrt{L\log(t)/w}, \text{ and }\bar{\tilde{S}}_i(w) = \frac{1}{w}\sum_{\tau = 1}^{w}\tilde{S}_i(\tau),
\end{align} 
where $\tilde{S}_i(\tau)$ is the $\tau$-th Ph2 service observation collected from queue $i$.
We have that
\begin{align}\label{eqn:hoeffding_like_lemma}
    \mathbb{P}\{ |\bar{\tilde{S}}_i(w) - \bar{S}_i| > c_{t,w}\} \leq \frac{2}{\pi_{\text{min}}}t^{-\kappa}.
\end{align}
\end{lemma}
\begin{proof}
Now, we prove Lemma~\ref{lemma:hoeffding_like_lemma}. In particular, we prove that
\begin{align}
    &\mathbb{P}\left\{\bar{\tilde{S}}_i(w) > \bar{S}_i + c_{t,w }\right\} \leq \frac{1}{\pi_{\text{min}}}t^{-\kappa}.
\end{align}
Using the same arguments, we can prove 
\begin{align}
    &\mathbb{P}\left\{\bar{\tilde{S}}_i(w) < \bar{S}_i - c_{t,w }\right\} \leq \frac{1}{\pi_{\text{min}}}t^{-\kappa},
\end{align}
which gives the result. 

For any initial distribution $\vec{q}$ of states, we have that the $N_q$ defined in Lemma~\ref{lemma:Markov_Hoeffding} satisfies 
\begin{align}\label{eqn:nq_bnd}
    N_q = \max_{k \in [m_i]} \frac{q_k}{\pi^i_k}   \leq \frac{1}{\pi_{\text{min}}}.
\end{align}
Notice that
\begin{align}
     &\mathbb{P}\left\{\bar{\tilde{S}}_i(w) > \bar{S}_i + c_{t,w }\right\} = \mathbb{P}\left\{\frac{1}{w}\sum_{\tau =1}^w[\tilde{S}_i(\tau) -\bar{S}_i]>  c_{t,w }\right\} 
\end{align}
We show that $\mathbb{P}\left\{\frac{1}{w}\sum_{\tau =1}^w[\tilde{S}_i(\tau) -\bar{S}_i]>  c_{t,w }\right\}  \leq \frac{1}{\pi_{\text{min}}}t^{-\kappa}$ which establishes the result.

\noindent
\textbf{Case 1:} $t = 1$: In this case, we have $c_{t,w} = 0$ (See~\eqref{eqn:c_t_w}). We trivially have the result since $1/\pi_{\text{min}} \geq 1$.
\noindent
\textbf{Case 2: } $t>1, c_{t,w }> 1$: Notice that $\tilde{S}_i(\tau) -\bar{S}_i \leq 1$. Hence, we have
\begin{align}
    \mathbb{P}\left\{\frac{1}{w}\sum_{\tau =1}^w[\tilde{S}_i(\tau) -\bar{S}_i]>  c_{t,w }\right\}  = 0,
\end{align}
which establishes the result.

\noindent
\textbf{Case 3: } $t>1,c_{t,w } \leq 1$:
Notice that $\{\tilde{S}_i(\tau):\tau \in \mathbb{N}\}$ is a Markov chain, which follows from the strong Markov property due to the way
in which we design phase 2 of each cycle. This chain has the same transition matrix $\vec{P}^i$ and stationary distribution $\vec{\pi}^i$ as the original
chain. Also, notice that since $t>1$, we have $c_{t,w}>0$. Hence, we can use Lemma~\ref{lemma:Markov_Hoeffding} on the chain $\{\tilde{S}_i(\tau):\tau \in \mathbb{N}\}$ with the function $f:\mathcal{S}_i \mapsto \mathbb{R}$ defined by $f(s) = s$ for each $s \in \mathcal{S}_i$. It is easy to see that $\vec{\pi^i}(f) = \bar{S}_i$. We have
\begin{align}
    \mathbb{P}\left\{\frac{1}{w}\sum_{\tau =1}^w[\tilde{S}_i(\tau) -\bar{S}_i]>  c_{t,w }\right\} &\leq N_q\exp\left(-\frac{wc_{t,w}^2\epsilon^i}{2} \right) \leq_{(a)} \frac{1}{\pi_{\text{min}}}\exp\left(-\frac{wc_{t,w}^2\epsilon^i}{2} \right) \nonumber\\& =_{(b)}\frac{1}{\pi_{\text{min}}}\exp\left(-\frac{L\log(t)\epsilon^i}{2} \right) \leq_{(c)}\frac{1}{\pi_{\text{min}}}\exp\left(-\frac{L\log(t)\underline{\epsilon}}{2} \right) \nonumber\\&\leq_{(d)}\frac{1}{\pi_{\text{min}}}\exp\left(-\kappa\log(t)\right) = \frac{1}{\pi_{\text{min}}}t^{-\kappa}
\end{align}
where for (a) we have used \eqref{eqn:nq_bnd}, (b) uses the definition of $c_{t,w}$ in \eqref{eqn:c_t_w}, (c) uses $\underline{\epsilon} \leq \epsilon^i$ for each $i \in \mathcal{N}$ (Assumption~\textbf{A6}), and (d) uses $L \geq \frac{2\kappa}{\underline{\epsilon}}$.

\end{proof}

Finally, we are ready to prove Lemma~\ref{lemma:Omega_event_lemma}. For positive integers $t,w$, define $c_{t,w} = \sqrt{L\log(t)/w}$. 
 First, notice that by time $\alpha_k-d-1$ we have observed $(k-1)$ returns back to the set $\{s_i:  i\in \mathcal{N}\}$. Hence, we have that $N(\alpha_k-d-1)\geq (k-1)$. Hence,
\begin{align}\label{eqn:union_bnd}
   \Omega_{k}^c &\subseteq \{|\bar{\tilde{S}}_i(N_i(\alpha_k-d-1)) -\bar{S}_i| > c_{N(\alpha_k-d-1),N_i(\alpha_k-d-1)}\text{ for some } i \in [n]\} \nonumber\\&\subseteq \{|\bar{\tilde{S}}_i(w) -\bar{S}_i| > c_{t,w } \text{ for some } t \geq (k-1),  w \leq t, \text{ with } w,t \in \mathbb{N},\text{ and  } i \in [n]\} 
\end{align}
Hence, 
\begin{align}
    \mathbb{P}\{\Omega^c_{k}\} &\leq \sum_{i = 1}^n\sum_{t = (k-1)}^{\infty}\sum_{w = 1}^t \mathbb{P}\left\{|\bar{\tilde{S}}_i(w) -\bar{S}_i| > c_{t,w }\right\}\leq_{(a)} \frac{2n}{\pi_{\text{min}}}\sum_{t = (k-1)}^{\infty} t^{-(\kappa-1)}   \leq \frac{2n}{\pi_{\text{min}}(\kappa-2)(k-2)^{\kappa-2}}\nonumber
\end{align}
where the first inequality follows from the union bound and \eqref{eqn:union_bnd}, (a) follows from Lemma~\ref{lemma:hoeffding_like_lemma}, and for the last inequality, we have used for $x >1$, $\sum_{\tau = a}^{\infty} \tau^{-x} \leq \frac{1}{(x-1)(a-1)^{x-1}}$, whenever $a \geq 2$.    
\section{Proof of Lemma~\ref{lemma:w_t_q_t}}\label{app:w_t_q_t}
For parts (1) and (2), condition on $\mathcal{H}(\alpha_k)$. The scheduled queue \(y_k\) is determined by \(\mathcal H(\alpha_k)\). The hitting-time moment bounds below hold uniformly over its possible states at the start of the cycle. Let $T_{k,1}$ denote the time from $\alpha_k$ until the first
visit of queue $y_k$ to its regeneration state $s^{y_k}$, and let
$T_{k,2}$ denote the subsequent return time to $s^{y_k}$. During an
initialization-stage cycle, we set $T_{k,1}=0$. By the Markov and strong
Markov properties, respectively, and Assumption~\textbf{A4},
\begin{align}
\mathbb{E}\!\left[T_{k,j}+1\mid\mathcal{H}(\alpha_k)\right]
&\leq \gamma, \qquad j\in\{1,2\}, \\
\mathbb{E}\!\left[(T_{k,j}+1)^2\mid\mathcal{H}(\alpha_k)\right]
&\leq \sigma^2, \qquad j\in\{1,2\}.
\end{align}
Since
\[
\alpha_{k+1}-\alpha_k=T_{k,1}+T_{k,2}+d+1,
\]
we obtain
\begin{align}
\mathbb{E}\!\left[
\alpha_{k+1}-\alpha_k
\,\middle|\,
\mathcal{H}(\alpha_k)
\right]
&\leq 2\gamma+d.
\end{align}
Moreover, using $(x+y)^2\leq 2x^2+2y^2$, we have
\begin{align}
&\mathbb{E}\!\left[
(\alpha_{k+1}-\alpha_k)^2
\,\middle|\,
\mathcal{H}(\alpha_k)
\right] \nonumber\\
&\quad =
\mathbb{E}\!\left[
(T_{k,1}+T_{k,2}+d+1)^2
\,\middle|\,
\mathcal{H}(\alpha_k)
\right] \nonumber\\
&\quad \leq
2\mathbb{E}\!\left[
(T_{k,1}+1)^2
\,\middle|\,
\mathcal{H}(\alpha_k)
\right]
+
2\mathbb{E}\!\left[
(T_{k,2}+d)^2
\,\middle|\,
\mathcal{H}(\alpha_k)
\right] \nonumber\\
&\quad \leq
4\sigma^2+4\gamma d+2d^2.
\end{align}
This proves parts (1) and (2).

Next we prove (3). We consider two cases $c(t)>1$ and $c(t) = 1$ separately. If $c(t) >1$, we have that $W_i(t) = Q_i(\alpha_{c(t)} - d)$, which establishes the lemma since the queue can change by at most 1 in each time slot. This is because the arrivals and service are in $[0,1]$. If $c(t) = 1$, we have $W_i(t) = 0$. Hence, $Q_i(t) - W_i(t) = Q_i(t) \leq t \leq t - \alpha_1 + d$.

Now we prove (4). Again, we consider the two cases $c(t) = 1$ and $c(t) >1$. First, we consider the case $c(t)>1$. For $k\geq 1$, define
\[
\beta_k=\alpha_{k+1}-d-1,
\]
which is the terminal-return slot of cycle $k$. For every $k\geq2$,
\begin{align}
\{\alpha_k\leq t<\alpha_{k+1}\}
=
\{\beta_{k-1}\leq t-d-1<\beta_k\}.
\end{align}
The event on the right is determined by $\mathcal{H}(t-d)$. On this
event,
\begin{align}
W_i(t)&=Q_i(\beta_{k-1}+1),\\
Y_i(t)&=\mathbbm{1}\{y_k=i\}.
\end{align}
Both quantities are $\mathcal{H}(\beta_{k-1}+1)$-measurable. Moreover,
$\beta_{k-1}+1\leq t-d$ on the event above, and hence they are
$\mathcal{H}(t-d)$-measurable. For the case $c(t) = 1$, the event
$\{c(t)=1\}=\{t-d-1<\beta_1\}$ is also
$\mathcal{H}(t-d)$-measurable, and $W_i(t)=0$ while the scheduled queue
is predetermined. This proves part~(4).
\section{Proof of Lemma~\ref{lemma:drift_lemma__}}\label{app:drift_lemma__}
Notice that from the queueing equation~\eqref{eqn:queue_eqn_2}, we have 
\begin{align}
    Q^2_i(t+1) &\leq \left[Q_i(t)+A_i(t) -  S_i(t)Y_i(t)\right]^2 \nonumber\\& \leq Q^2_i(t) + A^2_i(t) + S^2_i(t)Y^2_i(t) + 2Q_i(t)\left[A_i(t)- S_i(t)Y_i(t)\right] \nonumber\\& \leq Q^2_i(t) + 2 +2Q_i(t)\left[A_i(t)- S_i(t)Y_i(t)\right]\nonumber
\end{align} 
for all $i \in \mathcal{N}$. Summing the above inequality for $i \in \mathcal{N}$, we have 
\begin{align}
    &\lVert \vec{Q}(t+1)\rVert^2\leq \lVert \vec{Q}(t)\rVert^2 + 2n + 2\sum_{i \in \mathcal{N}}Q_i(t)\left[A_i(t)- S_i(t)Y_i(t)\right] \nonumber \\&\leq \lVert \vec{Q}(t)\rVert^2 + 2n + 2\sum_{i \in \mathcal{N}}Q_i(t)\left[A_i(t)- \bar{S}_iY_i(t)\right] + 2\sum_{i \in \mathcal{N}}Q_i(t)Y_i(t)[\bar{S}_i - S_i(t)]\nonumber \\&= \lVert \vec{Q}(t)\rVert^2 + 2n + 2\sum_{i \in \mathcal{N}}Q_i(t)\left[A_i(t)- \bar{S}_iY_i(t)\right] + 2\sum_{i \in \mathcal{N}}[Q_i(t)-W_i(t)]Y_i(t)[\bar{S}_i - S_i(t)]\nonumber\\&\ \ \ \ + 2\sum_{i \in \mathcal{N}}W_i(t)Y_i(t)[\bar{S}_i - S_i(t)]\nonumber \\&\leq \lVert \vec{Q}(t)\rVert^2 + 2n + 2\sum_{i \in \mathcal{N}}Q_i(t)\left[A_i(t)- \bar{S}_iY_i(t)\right] + 2n(t-\alpha_{c(t)}+d)\nonumber\\&\ \ \ \ + 2\sum_{i \in \mathcal{N}}W_i(t)Y_i(t)[\bar{S}_i - S_i(t)]
\end{align}
where the last inequality follows since $Y_i(t) \in \{0,1\}$, and $\bar{S}_i-S_i(t)\in [-1,1]$ and $|Q_i(t)- W_i(t)| \leq |t-\alpha_{c(t)}+d|$. The last inequality above follows since if $c(t) >1$, $|Q_i(t)- W_i(t)| = |Q_i(t)- Q_i(\alpha_{c(t)}-d)| \leq |t-\alpha_{c(t)}+d|$, and if $c(t) =1$, $|Q_i(t)- W_i(t)| = |Q_i(t)| \leq |t-1| \leq |t - \alpha_1| \leq |t-\alpha_1 + d|$. Dividing by 2 we have the result.
\section{Proof of Lemma~\ref{lemma:1_r_t_omega}}\label{app:1_r_t_omega}
 For $k \in \mathbb{N}$, define the binary variable $R^k$ that denotes whether cycle $k$ is a main operation cycle.
    We have that  
    \begin{align}
        \sum_{t=1}^H\mathbb{E}\{[1-R(t)\mathbbm{1}\{\Omega_{c(t)}\}]\}& = \mathbb{E}\left\{\sum_{t=1}^H[1-R(t)\mathbbm{1}\{\Omega_{c(t)}\}]\right\}\nonumber\\& \leq \mathbb{E}\left\{\sum_{k=1}^{\infty}\mathbbm{1}\{\alpha_k \leq H\}(\alpha_{k+1}-\alpha_k)[1-R^k\mathbbm{1}\{\Omega_{k}\}]\right\}\nonumber\\& \leq  \mathbb{E}\left\{\sum_{k=1}^{\infty}(\alpha_{k+1}-\alpha_k)[1-R^k\mathbbm{1}\{\Omega_{k}\}]\right\}\nonumber\\& =  \mathbb{E}\left\{\sum_{k=1}^{n}(\alpha_{k+1}-\alpha_k)\right\}+\mathbb{E}\left\{\sum_{k=n+1}^{\infty}(\alpha_{k+1}-\alpha_k)[1-\mathbbm{1}\{\Omega_{k}\}]\right\}\nonumber\\& \leq_{(a)}  (2\gamma+d)n+(2\gamma+d)\mathbb{E}\left\{\sum_{k=n+1}^{\infty}[1-\mathbbm{1}\{\Omega_{k}\}]\right\}\nonumber\\& =  (2\gamma+d)n+(2\gamma+d)\sum_{k=n+1}^{\infty}\mathbb{P}\{\Omega^c_{k}\}\nonumber\\& \leq  (2\gamma+d)(n+1)+(2\gamma+d)\sum_{k=n+2}^{\infty}\mathbb{P}\{\Omega^c_{k}\}\nonumber\\& \leq_{(b)}  (2\gamma+d)(n+1)+(2\gamma+d)\sum_{k=n+2}^{\infty}\frac{2n}{\pi_{\text{min}}(\kappa-2)(k-2)^{\kappa-2}}\nonumber\\& \leq  (2\gamma+d)\left[(n+1)+\frac{2n \zeta(\kappa-2)}{\pi_{\text{min}}(\kappa-2)}\right]
    \end{align}
where (a) follows by combining Lemma~\ref{lemma:w_t_q_t}-1 with the fact that $\Omega_{k}$ is $\mathcal{H}(\alpha_{k})$-measurable and (b) uses Lemma~\ref{lemma:Omega_event_lemma}.
\section{Proof of Lemma~\ref{lemma:UCB_cross_term}}\label{app:UCB_cross_term}
   First, notice that for $k > \lceil H/d \rceil$, we have $\alpha_k >H$, since each cycle has at least $d$ time slots. Let $M_i$ denote the number of cycles in which the queue $i$ is assigned in the first $\lceil H/d \rceil$ cycles. We have
    \begin{align}
        &\sum_{t=1}^H\sum_{i \in \mathcal{N}}\mathbb{E}\{f_i(\alpha_{c(t)} -d- 1)Y_i(t)R(t)\} \nonumber\\&\leq \sum_{k=n+1}^{\infty}\sum_{i \in \mathcal{N}}\mathbb{E}\{(\alpha_{k+1} - \alpha_k)\mathbbm{1}\{H \geq \alpha_k\}f_i(\alpha_{k} -d- 1)Y_i(\alpha_k)\} \nonumber\\&=_{(a)} \sum_{k=n+1}^{ \lceil H/d \rceil}\sum_{i \in \mathcal{N}}\mathbb{E}\{(\alpha_{k+1} - \alpha_k)\mathbbm{1}\{H \geq \alpha_k\}f_i(\alpha_{k} -d- 1)Y_i(\alpha_k)\}\nonumber\\&\leq_{(b)}  (2\gamma+d)\sum_{k=n+1}^{ \lceil H/d \rceil}\sum_{i \in \mathcal{N}}\mathbb{E}\{f_i(\alpha_{k} -d- 1)\mathbbm{1}\{H \geq \alpha_k\}Y_i(\alpha_k)\}\nonumber\\& \leq (2\gamma+d)\sum_{k=n+1}^{\lceil H/d \rceil}\sum_{i \in \mathcal{N}}\mathbb{E}\left\{Y_i(\alpha_k)\mathbbm{1}\{H \geq \alpha_k\}\sqrt{\frac{L\log(N(\alpha_k-d-1))}{N_i(\alpha_k - d-1)}}\right\}\nonumber\\& \leq_{(c)}(2\gamma+d)\sum_{k=n+1}^{\lceil H/d \rceil}\sum_{i \in \mathcal{N}}\mathbb{E}\left\{Y_i(\alpha_k)\mathbbm{1}\{H \geq \alpha_k\}\sqrt{\frac{L\log(H)}{N_i(\alpha_k - d-1)}}\right\}\nonumber\\& \leq(2\gamma+d)\sqrt{L\log(H)}\sum_{k=n+1}^{\lceil H/d \rceil}\sum_{i \in \mathcal{N}}\mathbb{E}\left\{Y_i(\alpha_k)\sqrt{\frac{1}{N_i(\alpha_k - d-1)}}\right\}\nonumber\\& \leq_{(d)}(2\gamma+d) \sqrt{L\log(H)}\sum_{k=n+1}^{\lceil H/d \rceil}\sum_{i \in \mathcal{N}}\mathbb{E}\left\{\mathbbm{1}\{y_k = i\}\sqrt{\frac{1}{1+\sum_{j=n+1}^{k-1}\mathbbm{1}\{y_j = i\}}}\right\}\nonumber\\&\leq(2\gamma+d) \sqrt{L\log(H)}\sum_{i \in \mathcal{N}}\mathbb{E}\left\{\sum_{\tau = 0}^{M_i-1}\sqrt{\frac{1}{1+\tau}}\right\}\nonumber\\&\leq(2\gamma+d) \sqrt{L\log(H)}\sum_{i \in \mathcal{N}}\mathbb{E}\left\{\sum_{\tau = 1}^{M_i}\sqrt{\frac{1}{\tau}}\right\}\nonumber\\&\leq(2\gamma+d) \sqrt{L\log(H)}\sum_{i \in \mathcal{N}}\mathbb{E}\left\{2\sqrt{M_i}\right\}\nonumber\\&\leq2(2\gamma+d) \sqrt{L\log(H)}\mathbb{E}\left\{\sqrt{n\left(\sum_{i\in \mathcal{N}}M_i\right)}\right\}\nonumber\\&\leq2(2\gamma+d) \sqrt{L\log(H)}\sqrt{\frac{Hn}{d}+n}
    \end{align}
    where (a) follows since $\mathbbm{1}\{H \geq \alpha_k\} = 0$ for $k > \lceil H/d\rceil$, (b) follows by combining Lemma~\ref{lemma:w_t_q_t}-1 with the fact that $\mathbbm{1}\{H \geq \alpha_k\}$, $f_i(\alpha_k-d-1)$, and $Y_i(\alpha_k)$ are all $\mathcal{H}(\alpha_k)$-measurable, (c) follows since $H \geq \alpha_k \geq \alpha_k -d-1 \geq N(\alpha_k-d-1)$, (d) follows since each channel is chosen at least once in a phase 2 time slot in the system initialization stage and at least once in a phase 2 time slot in each main operation cycle where it is assigned, and the last inequality follows since $\sum_{i \in \mathcal{N}} M_i \leq \lceil H/d \rceil \leq \frac{H}{d}+1$. Rearranging, we are done.
\section{Proof of Lemma~\ref{lemma:time_gap_sq}}\label{app:time_gap_sq}
We have that
        \begin{align}
            &\sum_{t=1}^H\mathbb{E}\{t-\alpha_{c(t)}+d\} \nonumber\\&\leq
            dH + \sum_{k=1}^{\infty}\mathbb{E}\left\{\mathbbm{1}\{\alpha_k \leq H\}\sum_{t = \alpha_k}^{\alpha_{k+1}-1}[t-\alpha_{k}]\right\}\nonumber\\&=_{(a)}
            dH + \sum_{k=1}^{\lceil H/d\rceil}\mathbb{E}\left\{\mathbbm{1}\{\alpha_k \leq H\}\sum_{t = \alpha_k}^{\alpha_{k+1}-1}[t-\alpha_{k}]\right\}\nonumber\\&\leq 
            dH + \sum_{k=1}^{\lceil H/d\rceil}\mathbb{E}\left\{\sum_{t = \alpha_k}^{\alpha_{k+1}-1}[t-\alpha_{k}]\right\}\nonumber\\&\leq 
            dH + \frac{1}{2}\sum_{k=1}^{\lceil H/d\rceil}\mathbb{E}\left\{(\alpha_{k+1}-\alpha_k)^2\right\}\nonumber\\&\leq_{(b)} 
            dH + \frac{1}{2}\sum_{k=1}^{\lceil H/d\rceil}[4\sigma^2 + 4\gamma d+2d^2]\nonumber\\&=  
            dH + \frac{1}{2}\lceil H/d\rceil[4\sigma^2 + 4\gamma d+2d^2]
        \end{align}
        where (a) follows since $\alpha_k> H$ for $k > \lceil H/d \rceil$, which follows since each cycle has at least $d$ time slots, (b) follows from Lemma~\ref{lemma:w_t_q_t}-2.
\section{Proof of Lemma~\ref{lemma:mixing_lemma}}\label{app:mixing_lemma}
Recall the definition of the multiplicative symmetrization $\vec{\hat{P}}^i$ of $\vec{P}^i$ in Assumption~\textbf{A5}. Recall that $\epsilon^i >0$ is the gap between the largest and the second largest eigenvalues of $\vec{\hat{P}}^i$ (Assumption~\textbf{A5}), and $\underline{\epsilon} $ is a known positive lower bound of $\epsilon^i$.

Let $\vec{h} \in \mathbb{R}^{m_i}$ be a vector such that $\sum_{j=1}^{m_i}\pi^i_j h_j = 0$. From the standard $L^2(\pi_i)$ contraction inequality, we have for each positive integer $m$,
\begin{align}\label{eqn:spec_contrac}
\|(\vec{P}^i)^m h\|_{2,\vec{\pi}^i}
\leq
(1-\epsilon_i)^{m/2}\|h\|_{2,\vec{\pi}^i}.
\end{align}
where for $\vec{x} \in \mathbb{R}^{m_i}$, $\|x\|_{2,\vec{\pi}^i} = \sqrt{\sum_{j=1}^{m_i}\pi^i_jx_j^2}$. 

Notice that for $t \in \mathbb{N}$,
\begin{align}
    \mathbb{E}\{S_i(t)|S_i(0) \sim \vec{q}\} = \vec{q}^{\top}(\vec{P}^i)^t\hat{\vec{s}}^i
\end{align}
where $\hat{\vec{s}}^i = [s^i_1,s^i_2,\dots,s^i_{m_i}]^{\top}$. Since $(\vec{P}^i)^t$ is a row stochastic matrix, we have \begin{align}
    \bar{S}_i = \vec{q}^{\top}\bar{S}_i\vec{1} =  \vec{q}^{\top}(\vec{P}^i)^t\bar{S}_i\vec{1}
\end{align}
Hence,
\begin{align}
    \mathbb{E}\{S_i(t)|S_i(0) \sim \vec{q}\} - \bar{S}_i =\vec{q}^{\top}(\vec{P}^i)^t\left[\hat{\vec{s}}^i -\bar{S}_i\vec{1}\right]
\end{align}
Now, define $\vec{h} = \left[\hat{\vec{s}}^i -\bar{S}_i\vec{1}\right]$. It is easy to see that $\sum_{j=1}^{m_i} \pi^i_jh_j = 0$. Hence, from \eqref{eqn:spec_contrac}, we have that
\begin{align}
     |\mathbb{E}\{S_i(t)|S_i(0) \sim \vec{q}\} - \bar{S}_i| &= |\vec{q}^{\top}(\vec{P}^i)^t\left[\hat{\vec{s}}^i -\bar{S}_i\vec{1}\right]|\nonumber \\&\leq_{(a)} \lVert \vec{c} \rVert_{2,\vec{\pi}^i}\lVert (\vec{P}^i)^t\vec{h} \rVert_{2,\vec{\pi}^i}\nonumber \\&\leq_{(b)} (1-\epsilon_i)^{t/2}\lVert \vec{c} \rVert_{2,\vec{\pi}^i}\lVert \vec{h} \rVert_{2,\vec{\pi}^i}\nonumber \\&\leq_{(c)} \exp\left(-\frac{\epsilon_it}{2}\right)\lVert \vec{c} \rVert_{2,\vec{\pi}^i}\lVert \vec{h} \rVert_{2,\vec{\pi}^i}
\end{align}
where in (a) $\vec{c}$ is defined as $c_j = q_j/\pi^i_j$ and follows from the Cauchy-Schwarz inequality in $L^2(\pi_i)$, (b) follows from \eqref{eqn:spec_contrac}, (c) uses $1-x \leq e^{-x}$. Now, we use $\lVert \vec{h} \rVert_{2,\vec{\pi}^i} \leq 1$ (since $h_j \in [-1,1]$) and $\lVert \vec{c} \rVert_{2,\vec{\pi}^i} \leq 1/\sqrt{\pi_{\text{min}}}$ (since $\pi^i_j \geq \pi_{\text{min}}$) to obtain the result.
\end{document}